\documentclass[11pt]{amsart}

\usepackage[T1]{fontenc}
\usepackage[utf8]{inputenc}
\usepackage{amsmath,amssymb,amsthm,stmaryrd}
\usepackage[margin=2.6cm]{geometry}
\usepackage{enumerate}
\usepackage[colorlinks,citecolor=blue,linkcolor=blue,urlcolor=blue]{hyperref}

\newtheorem{theorem}{Theorem}[section]
\newtheorem{proposition}[theorem]{Proposition}
\newtheorem{lemma}[theorem]{Lemma}
\newtheorem{corollary}[theorem]{Corollary}
\theoremstyle{definition}

\newtheorem{assumption}[theorem]{Assumption}

\theoremstyle{remark}
\newtheorem{remark}[theorem]{Remark}

\numberwithin{equation}{section}

\newcommand{\E}{\mathbb{E}}
\newcommand{\PP}{\mathbb{P}}
\newcommand{\F}{\mathbb{F}}
\newcommand{\G}{\mathbb{G}}
\newcommand{\HH}{\mathbb{H}}
\newcommand{\cF}{\mathcal{F}}
\newcommand{\cG}{\mathcal{G}}
\newcommand{\cH}{\mathcal{H}}
\newcommand{\cB}{\mathcal{B}}
\newcommand{\cO}{\mathcal{O}}
\newcommand{\cT}{\mathcal{T}}
\newcommand{\hO}{\widehat\Omega}
\newcommand{\hF}{\widehat{\mathbb F}}
\newcommand{\hcF}{\widehat{\mathcal F}}
\newcommand{\hP}{\widehat{\PP}}
\newcommand{\hE}{\widehat{\E}}
\newcommand{\hR}{\widehat R}
\newcommand{\hV}{\widehat V}
\newcommand{\1}{\mathbf 1}
\newcommand{\Do}{D^{o,\F}}
\newcommand{\lb}{\llbracket}
\newcommand{\rb}{\rrbracket}
\DeclareMathOperator*{\esssup}{ess\,sup}

\begin{document}
	
	\title[Optimal stopping before and after a random time]{The optimal stopping problem in a progressively enlarged filtration:\\ before and after the random time}
	
	\author{Badr Elmansouri}
	\address{Cadi Ayyad University, National School of Applied Sciences of Marrakech (ENSA-M), Avenue Abdelkrim Khattabi, BP 575, Gu\'eliz, Marrakech 40000, Morocco}
	\email{b.elmansouri@uca.ac.ma}

	\begin{abstract}
		Let $\tau$ be a random time and $\G$ the progressive enlargement of a filtration $\F$ with $\tau$. The $\G$-optimal stopping problem is well understood when the reward is stopped at $\tau$. We consider instead a general $\G$-adapted reward on a finite or infinite horizon, which may keep evolving after $\tau$. Using a canonical product space that carries the joint law of $(\omega,\tau(\omega))$, we prove that, for an arbitrary random time and without any assumption on its Az\'ema supermartingale $G$, the $\G$-Snell envelope coincides after $\tau$ with the pull-back of a Snell envelope on the product space, and before $\tau$ with $(U-\widetilde A)/G$, where $U$ is the $\F$-Snell envelope of an explicit $\F$-reward that incorporates the value at default. We characterise the optimal stopping times, describe the minimal and maximal ones, give the semimartingale decomposition of the value process, and relax the integrability assumptions. When the reward is stopped at $\tau$, we recover the main results of Choulli and Alsheyab \cite{CA24}. Under Jacod's absolute continuity hypothesis, all objects become $\F$-observable through a measurable family of density-weighted $\F$-Snell envelopes. In intensity models, the problem reduces to a family of reflected BSDEs after default and a single reflected BSDE before default, whose driver contains the value at default.
	\end{abstract}
	
	
	\maketitle
	
	\section{Introduction}
	
	Random times model events whose occurrence cannot be predicted from the public flow of information: the default time of a firm in credit risk, the death time of an insured in life insurance, or more generally the end of an uncertain horizon. If $\F=(\cF_t)_{t\ge0}$ denotes the public information and $\tau$ such a random time, the information of an agent who also observes the occurrence of $\tau$ is the progressive enlargement $\G$ of $\F$ with $\tau$, that is the smallest right-continuous filtration containing $\F$ and making $\tau$ a stopping time. For this informational setting, Choulli and Alsheyab~\cite{CA24} recently analysed the optimal stopping problem
	\begin{equation}\label{eq:OSP-intro}
		S^\G_\sigma=\esssup_{\theta\in\cT_{\sigma,T}(\G)}\E\big[X^\G_\theta\,\big|\,\cG_\sigma\big]
	\end{equation}
	when the reward $X^\G$ is \emph{stopped at $\tau$}, i.e. $X^\G=(X^\G)^\tau$. Under the sole condition that the Az\'ema supermartingale $G_t=\PP(\tau>t\,|\,\cF_t)$ is positive, they parametrised the reward by $\F$-processes, derived the structure of the Snell envelope and related the $\G$- and $\F$-optimal stopping times. The stopped case is natural for claims that are liquidated at default, but many contracts and decision problems go on after the random time: an American claim whose underlying is affected by the default of a counterparty, a recovery payment whose amount depends on the post-default dynamics, or an insurance decision taken after the death of a relative. In these cases the reward keeps evolving after $\tau$, and the agent decides whether to stop at, before or after $\tau$.
	
	The purpose of this paper is to solve \eqref{eq:OSP-intro} for a general $\G$-adapted reward on a horizon $[0,T]$, $T\in(0,\infty]$, before and after $\tau$. The main difficulty is the computation of conditional expectations given $\cG_t$ on the event $\{\tau\le t\}$. Before $\tau$ the classical key lemma \cite[XX.75]{DMM92} reduces them to $\F$-conditional expectations, and this is why the stopped case can be treated for an arbitrary random time. After $\tau$, the filtration $\G$ coincides with the initially enlarged filtration $\HH=\F\vee\sigma(\tau)$, and the literature usually works under Jacod's density hypothesis \cite{Jacod85,EKJJ10} or with honest times \cite{Jeulin80,AJ17}. In stochastic control, Pham~\cite{Pham10} used the density hypothesis to decompose a control problem in the global filtration into control problems in the reference filtration, between consecutive default times; Kharroubi and Lim~\cite{KL14} gave the corresponding decomposition for BSDEs with jumps. For optimal stopping, Esmaeeli and Imkeller~\cite{EI15} studied American options under an initial enlargement satisfying the density hypothesis, and Soane~\cite{Soane22} proposed a transfer of the Snell envelope in the enlarged filtration under Jacod's hypothesis.
	
	Our approach differs in two respects. First, we keep the framework of~\cite{CA24}: before $\tau$ we need no assumption at all on $\tau$ (not even $G>0$), and the decomposition is expressed with the same $\F$-objects (Az\'ema supermartingale, dual optional projection of the default process). Second, we treat the after-default part for an \emph{arbitrary} random time by means of a canonical product space $(\hO,\hF,\hP)$, where $\hO=\Omega\times[0,\infty]$, $\hcF_t=\cF_t\otimes\cB$ and $\hP$ is the joint law of $(\omega,\tau(\omega))$. The map $\iota(\omega)=(\omega,\tau(\omega))$ transports $\hF$ onto $\HH$, and conditional expectations, supermartingales and Snell envelopes are transported with it. This device is classical for initial enlargements (see e.g.~\cite{EI15,AJ17}); here it allows us to separate cleanly what depends on the law of $\tau$ from what does not. Jacod's hypothesis is used only afterwards, to express the product-space objects in terms of $\F$.
	
	Our main results are the following.
	\begin{enumerate}[(1)]
		\item \emph{After default} (Theorem~\ref{thm:after}): for any random time, the $\G$-Snell envelope coincides on $\lb\tau,T\rb$ with the $\HH$-Snell envelope of the reward, which is the pull-back $M=\hV\circ\iota$ of a Snell envelope $\hV$ on the product space.
		\item \emph{Dynamic programming at $\tau$} (Theorem~\ref{thm:DP}): before $\tau$, the problem is equivalent to an optimal stopping problem with a reward stopped at $\tau$, in which the payoff at $\tau$ is replaced by the value at default $M_\tau$.
		\item \emph{Global representation} (Theorem~\ref{thm:main}): for every random time,
		\[
		S^\G=\frac{U-\widetilde A}{G}\,\1_{\lb0,\tau\llbracket}+M\,\1_{\lb\tau,T\rb},\qquad
		\widetilde A=\int_{(0,\cdot]}h^{op}_s\,d\Do_s,
		\]
		where $U$ is the $\F$-Snell envelope of the $\F$-reward $\widetilde X={}^{o,\F}(X^\G\1_{\lb0,\tau\llbracket})+\widetilde A$ and $h^{op}$ is the $\F$-optional version of the value at default.
		\item \emph{Optimal stopping times} (Proposition~\ref{prop:optimal}, Lemma~\ref{lem:charact}, Proposition~\ref{prop:maximal}): a $\G$-stopping time is optimal if and only if it is built from an optimal time of the $\F$-problem with reward $\widetilde X$ before $\tau$ and from an optimal time of the after-default problem; the minimal and maximal optimal times are obtained in this way.
		\item \emph{Semimartingale structure} (Theorem~\ref{thm:decomp}): the decomposition of $S^\G$ on the whole horizon, with the risks of \cite{CDV20} before $\tau$ (pure financial, correlation and pure default risks) and a martingale after $\tau$ transported from the product space.
		\item \emph{Weaker integrability} (Theorems~\ref{thm:relax} and~\ref{thm:CA}): the representation persists when only the negative part of the reward has an integrable supremum, and under the integrability alternatives of \cite{CA24}, including their representation under the probability $\widetilde Q$; for these alternatives we reduce the problem to \cite[Theorem~3]{CA24} through the dynamic programming principle.
		\item \emph{Jacod's hypothesis} (Theorem~\ref{thm:Jacod}): if $\PP(\tau\in du\,|\,\cF_t)=p_t(u)\eta(du)$, then $\hV=S^a/p$, where $(S^a(u))_u$ is a measurable family of $\F$-Snell envelopes of the weighted rewards $Y(u)p(u)$, built with the parameter-dependent stochastic calculus of Stricker and Yor~\cite{SY78}. Moreover $\widetilde A_t=\int_{(0,t]}S^a_u(u)\,\eta(du)$. The independent and immersed cases follow.
		\item \emph{Intensity models} (Corollary~\ref{cor:RBSDE}): in a Brownian filtration with a Cox default time, the pre-default value solves a reflected BSDE with driver $\lambda_t(h_t-y)$, where $h$ is the value at default, and the after-default values solve a family of reflected BSDEs indexed by the default date.
	\end{enumerate}
	
	Remark~\ref{rem:comparison} lists precisely which results of \cite{CA24} are recovered.
	
	The paper is organised as follows. Section~\ref{sec:setting} introduces the setting, the product space and the tools from progressive enlargement and optimal stopping. Section~\ref{sec:param} formulates the problem and parametrises the reward after $\tau$. Section~\ref{sec:main} contains the main results for an arbitrary random time. Section~\ref{sec:Jacod} makes them explicit under Jacod's hypothesis, and Section~\ref{sec:RBSDE} treats intensity models and reflected BSDEs. Section~\ref{sec:example} gives an elementary example and concludes.
	
	\section{Setting and preliminaries}\label{sec:setting}
	
	\subsection{Filtrations and the random time}
	Let $(\Omega,\cF,\PP)$ be a complete probability space endowed with a filtration $\F=(\cF_t)_{t\ge0}$ satisfying the usual conditions, and let $T\in(0,\infty]$ be a horizon. When $T=\infty$, the interval $[0,T]$ stands for $[0,\infty]$, $\cF_\infty:=\bigvee_t\cF_t$, processes on $[0,T]$ are defined at $t=\infty$, ``càdlàg'' means càdlàg on $[0,\infty)$, and stopping times take values in $[0,\infty]$; in this case we set $D_\infty:=1$ (so that $D$ jumps at $\infty$ on $\{\tau=\infty\}$), whence $\widetilde G_\infty=\PP(\tau=\infty\,|\,\cF_\infty)$ and $G_\infty=0$, and every positivity condition on $G$ is understood on $[0,T]\cap[0,\infty)$. A random time is an $\cF$-measurable random variable $\tau$ with values in $[0,\infty]$. We set
	\[
	D:=\1_{\lb\tau,\infty\llbracket},\qquad
	\cG_t:=\bigcap_{s>t}\big(\cF_s\vee\sigma(\tau\wedge s)\big)\vee\mathcal N,\qquad \G:=(\cG_t)_{t\ge0},
	\]
	where $\mathcal N$ is the class of $\PP$-null sets. The process $D$ jumps at $\tau$; $\G$ is the progressive enlargement of $\F$ with $\tau$, the smallest filtration satisfying the usual conditions, containing $\F$ and making $\tau$ a stopping time. We associate with $\tau$ the Az\'ema supermartingales
	\[
	G_t:={}^{o,\F}\big(\1_{\lb0,\tau\llbracket}\big)_t=\PP(\tau>t\,|\,\cF_t),\qquad
	\widetilde G_t:={}^{o,\F}\big(\1_{\lb0,\tau\rb}\big)_t=\PP(\tau\ge t\,|\,\cF_t),
	\]
	and the $\F$-dual optional projection $\Do$ of $D$, restricted to $[0,T]$: for every bounded $\F$-optional process $H$,
	\begin{equation}\label{eq:Do}
		\E\Big[\int_{(0,T]}H_s\,dD_s\Big]=\E\big[H_\tau\1_{\{0<\tau\le T\}}\big]=\E\Big[\int_{(0,T]}H_s\,d\Do_s\Big].
	\end{equation}
	For a filtration $\HH'$ and two $\HH'$-stopping times $\sigma\le\rho$, $\cT_{\sigma,\rho}(\HH')$ denotes the set of $\HH'$-stopping times with values in $\lb\sigma,\rho\rb$. Optional and dual optional projections are taken with respect to $\PP$ unless stated otherwise. For an $\HH'$-stopping time $\rho$, $X^\rho:=X_{\rho\wedge\cdot}$ is the process stopped at $\rho$, and $\lb\rho_1,\rho_2\rb$, $\lb\rho_1,\rho_2\llbracket$, $\rrbracket\rho_1,\rho_2\rb$ denote stochastic intervals, with $\lb\rho\rb:=\lb\rho,\rho\rb$ the graph of $\rho$. For a semimartingale $X$ and an $X$-integrable process $H$, $H\bullet X:=\int_{(0,\cdot]}H_s\,dX_s$ is the stochastic integral, which is a Lebesgue--Stieltjes integral when $X$ has finite variation; $[X,Y]$ is the quadratic covariation of two semimartingales and $\mathcal E(X)$ the Dol\'eans-Dade exponential of $X$. We use the convention $0/0=0$.
	
	We recall two classical facts; see \cite[XX.75]{DMM92} and \cite[Lemmas~2 and~3]{CA24} (the proofs given there do not use the positivity of $G$).
	
	\begin{lemma}\label{lem:key}
		\begin{enumerate}[(a)]
			\item For every integrable random variable $\xi$ and every $t\ge0$,
			\[
			\E[\xi\,|\,\cG_t]\,\1_{\{t<\tau\}}=\frac{\E[\xi\1_{\{t<\tau\}}\,|\,\cF_t]}{G_t}\,\1_{\{t<\tau\}}\quad\text{a.s.}
			\]
			In particular $G_t>0$ a.s. on $\{t<\tau\}$.
			\item Let $\sigma_1\le\sigma_2$ be two $\F$-stopping times and $\theta$ a $\G$-stopping time such that $\sigma_1\wedge\tau\le\theta\le\sigma_2\wedge\tau$. Then there is an $\F$-stopping time $\sigma$ with $\sigma_1\le\sigma\le\sigma_2$ and $\sigma\wedge\tau=\theta$ a.s. In particular, for every $\theta\in\cT_{t,T}(\G)$ there is $\sigma\in\cT_{t,T}(\F)$ with $\sigma\wedge\tau=\theta\wedge\tau$.
		\end{enumerate}
	\end{lemma}
	
	\subsection{The product space and the initially enlarged filtration}\label{subsec:product}
	Let $\cB$ be the Borel $\sigma$-field of $[0,\infty]$ and set
	\[
	\hO:=\Omega\times[0,\infty],\qquad \hcF^0_t:=\cF_t\otimes\cB,\qquad \iota(\omega):=(\omega,\tau(\omega)).
	\]
	The map $\iota:\Omega\to\hO$ is $\cF/\cF\otimes\cB$-measurable, and $\iota^{-1}(\hcF^0_t)=\cF_t\vee\sigma(\tau)$, since $\iota^{-1}(A\times B)=A\cap\{\tau\in B\}$. We let $\hP$ be the image of $\PP$ by $\iota$ on $\hcF^0_T$, that is the joint law of $(\omega,\tau(\omega))$:
	\[
	\hP(A\times B):=\PP\big(A\cap\{\tau\in B\}\big),\qquad A\in\cF_T,\ B\in\cB.
	\]
	We denote by $\hF=(\hcF_t)_{t\in[0,T]}$ the usual augmentation of $(\hcF^0_t)_{t\in[0,T]}$ under $\hP$, by $\hE$ the expectation under $\hP$, and we define the filtration $\HH=(\cH_t)_{t\in[0,T]}$ by
	\[
	\cH_t:=\iota^{-1}(\hcF_t)\vee\mathcal N.
	\]
	Elements of $\hO$ are written $(\omega,u)$; the coordinate $u$ represents the value of the random time. A process on $\hO$ is written $\widehat Z_t(\omega,u)$ or $\widehat Z_t(u)$, and its pull-back is $(\widehat Z\circ\iota)_t(\omega):=\widehat Z_t(\omega,\tau(\omega))$. Note that $u$ is $\hcF_0$-measurable: on the product space, the random time is known from the start.
	
	\begin{lemma}\label{lem:product}
		\begin{enumerate}[(a)]
			\item $\PP\circ\iota^{-1}=\hP$ on $\hcF_T$; in particular $\iota^{-1}(N)$ is $\PP$-null for every $\hP$-null set $N$.
			\item $\HH$ satisfies the usual conditions, and $\cG_t\subset\cH_t$ for all $t\in[0,T]$.
			\item For every $\G$-stopping time $\rho\le T$ and every $A\in\cH_\rho$, we have $A\cap\{\tau\le\rho\}\in\cG_\rho$.
			\item (Transfer.) For every $\hcF_T$-measurable $\hP$-integrable $\xi$ and every $t\in[0,T]$,
			\[
			\E\big[\xi\circ\iota\,\big|\,\cH_t\big]=\hE\big[\xi\,\big|\,\hcF_t\big]\circ\iota\quad\PP\text{-a.s.}
			\]
			Consequently, if $\widehat Z$ is a càdlàg $(\hF,\hP)$-martingale (resp. supermartingale), then $\widehat Z\circ\iota$ is a càdlàg $(\HH,\PP)$-martingale (resp. supermartingale). If $\widehat\vartheta$ is an $\hF$-stopping time, then $\widehat\vartheta\circ\iota$ is an $\HH$-stopping time.
		\end{enumerate}
	\end{lemma}
	
	\begin{proof}
		(a) Both measures coincide on the $\pi$-system of rectangles $A\times B$, $A\in\cF_T$, $B\in\cB$, which generates $\hcF^0_T$; they also coincide on the completion, since $\iota^{-1}$ maps $\hP$-null sets to $\PP$-null sets.
		
		(b) Let $f$ be bounded and $\bigcap_{s>t}\cH_s$-measurable, and let $s_n\downarrow t$. For each $n$ there is a bounded $\hcF_{s_n}$-measurable $g_n$ with $f=g_n\circ\iota$ a.s. The function $g:=\limsup_ng_n$ is $\hcF_{s_m}$-measurable for every $m$, hence $\hcF_t$-measurable by right-continuity of $\hF$, and $f=g\circ\iota$ a.s. Thus $f$ is $\cH_t$-measurable and $\HH$ is right-continuous; it is complete by construction. For $s>t$ we have $\cF_s\vee\sigma(\tau\wedge s)\subset\cF_s\vee\sigma(\tau)=\iota^{-1}(\hcF^0_s)$, hence $\cG_t\subset\bigcap_{s>t}\iota^{-1}(\hcF^0_s)\vee\mathcal N\subset\cH_t$.
		
		(c) Fix $t\in[0,T]$ and let first $A\in\cH_t$. Up to a null set, $A=\iota^{-1}(\widehat A)$ with $\widehat A\in\hcF_t$, and for every $s>t$ there exists $\widehat A_s\in\hcF^0_s$ with $\hP(\widehat A\triangle\widehat A_s)=0$. Set $\cG^0_s:=\cF_s\vee\sigma(\tau\wedge s)$. The class of $B\in\hcF^0_s$ with $\iota^{-1}(B)\cap\{\tau\le t\}\in\cG^0_s$ is a $\sigma$-field (note that $\{\tau\le t\}\in\sigma(\tau\wedge s)$ for $t<s$) and it contains the rectangles $A'\times B'$, since $\{\tau\in B'\}\cap\{\tau\le t\}=\{\tau\wedge s\in B'\cap[0,t]\}$. Hence $\iota^{-1}(\widehat A_s)\cap\{\tau\le t\}\in\cG^0_s$, and $A\cap\{\tau\le t\}\in\cG^0_s\vee\mathcal N$ for all $s>t$. Since $\bigcap_{s>t}(\cG^0_s\vee\mathcal N)=\big(\bigcap_{s>t}\cG^0_s\big)\vee\mathcal N$ (by the $\limsup$ argument of (b)), we get $A\cap\{\tau\le t\}\in\cG_t$. Now let $\rho$ be a $\G$-stopping time and $A\in\cH_\rho$ (recall that $\rho$ is also an $\HH$-stopping time by (b)). For $t\in[0,T]$,
		\[
		A\cap\{\tau\le\rho\}\cap\{\rho\le t\}=\big(A\cap\{\rho\le t\}\cap\{\tau\le t\}\big)\cap\big(\{\tau\le\rho\}\cap\{\rho\le t\}\big).
		\]
		The first set belongs to $\cG_t$ by the fixed-time case applied to $A\cap\{\rho\le t\}\in\cH_t$, and the second belongs to $\cG_t$ because $\tau$ and $\rho$ are $\G$-stopping times. Thus $A\cap\{\tau\le\rho\}\in\cG_\rho$.
		
		(d) The random variable $\hE[\xi|\hcF_t]\circ\iota$ is $\cH_t$-measurable. For $\widehat A\in\hcF_t$, by (a),
		\[
		\E\big[\xi\circ\iota\;\1_{\iota^{-1}(\widehat A)}\big]=\hE[\xi\1_{\widehat A}]=\hE\big[\hE[\xi|\hcF_t]\1_{\widehat A}\big]=\E\big[\hE[\xi|\hcF_t]\circ\iota\;\1_{\iota^{-1}(\widehat A)}\big],
		\]
		which proves the identity. The statements on (super)martingales follow by applying it at fixed times; path properties are preserved by composition. Finally, $\{\widehat\vartheta\circ\iota\le t\}=\iota^{-1}(\{\widehat\vartheta\le t\})\in\cH_t$.
	\end{proof}
	
	\begin{remark}
		Lemma~\ref{lem:product}(b)--(c) expresses the well-known fact that $\G$ and the initially enlarged filtration $\HH$ coincide after $\tau$; see \cite[Proposition~5.25]{AJ17} under Jacod's hypothesis. Here no assumption on $\tau$ is needed, because we only use inclusions of $\sigma$-fields.
	\end{remark}
	
	\subsection{Facts on Snell envelopes}
	We recall standard results; see \cite{EK81} and \cite{KQ12} (and \cite[Appendix~D]{KS98} for a more regular setting). Let $\HH'$ be a filtration satisfying the usual conditions and $R$ a càdlàg $\HH'$-adapted process of class (D) on $[0,T]$.
	\begin{enumerate}[(S1)]
		\item There exists a càdlàg $\HH'$-supermartingale of class (D), the \emph{Snell envelope} $S=S(R,\HH')$ of $R$, such that for every $\HH'$-stopping time $\rho\le T$,
		\[
		S_\rho=\esssup_{\theta\in\cT_{\rho,T}(\HH')}\E[R_\theta\,|\,\cH'_\rho]\quad\text{a.s.}
		\]
		It is the smallest càdlàg $\HH'$-supermartingale dominating $R$, and $S_T=R_T$.
		\item For $\varepsilon>0$ and an $\HH'$-stopping time $\rho\le T$, set $D^\varepsilon_\rho:=\inf\{s\ge\rho:\ S_s\le R_s+\varepsilon\}\wedge T$. Then $S_\rho=\E[S_{D^\varepsilon_\rho}\,|\,\cH'_\rho]$ and $S_{D^\varepsilon_\rho}\le R_{D^\varepsilon_\rho}+\varepsilon$; hence $\E[R_{D^\varepsilon_\rho}|\cH'_\rho]\ge S_\rho-\varepsilon$.
		\item If an optimal stopping time for $S_\rho$ exists, then $D_\rho:=\inf\{s\ge\rho:\ S_s=R_s\}\wedge T$ is optimal and it is the smallest optimal stopping time.
	\end{enumerate}
	\emph{The case $T=\infty$.} No convergence of the reward at infinity is assumed: $R_\infty$ is an arbitrary $\cH'_\infty$-measurable variable, and the path of $R$ need not have a limit at $\infty$. We therefore separate the properties on $[0,\infty)$ from those at the terminal point. It is convenient to compactify time by the increasing bijection $\phi(t):=t/(1+t)$ from $[0,\infty]$ onto $[0,1]$. Through $\phi$, processes and stopping times on $[0,\infty]$ correspond to processes and stopping times on $[0,1]$ for the filtration $(\cH'_{\phi^{-1}(s)})_{s\in[0,1]}$, whose terminal $\sigma$-field $\cH'_\infty=\bigvee_t\cH'_t$ is also the left limit at $1$. The reward becomes right-continuous on $[0,1)$, with an arbitrary value at $1$. Facts (S1)--(S3) are then those of the finite horizon $1$ \cite{EK81}; they only use the right-continuity of $R$ and the class (D) property. In particular:
	\begin{enumerate}[(i)]
		\item the Snell envelope $S$ is càdlàg on $[0,\infty)$ and $S_\infty=R_\infty$; as a class (D) supermartingale on $[0,\infty]$, it has a limit $S_{\infty-}:=\lim_{t\to\infty}S_t$, and $S_{\infty-}\ge\lim_t\E[S_\infty|\cH'_t]=S_\infty$, so that $S$ may jump downwards at $\infty$;
		\item the Doob--Meyer decomposition $S=S_0+N-A$ holds on $[0,\infty]$, where $N$ is a uniformly integrable martingale with $N_\infty=N_{\infty-}$ and $A$ is predictable, non-decreasing and integrable, with $\Delta A_\infty=S_{\infty-}-R_\infty\ge0$ (the time $\infty$, which corresponds to the deterministic time $1$, is predictable);
		\item in (S2) and (S3) the hitting times are taken in $[\rho,\infty]$ with $\inf\emptyset=\infty$, and $S_\infty=R_\infty$; optimal times may take the value $\infty$.
	\end{enumerate}
	Likewise, optional and dual optional projections are taken on $[0,\infty]$; this is why $\Do$ may jump at $\infty$, by $\Delta\Do_\infty=\PP(\tau=\infty|\cF_\infty)=\widetilde G_\infty$, while $G_\infty=0$. For (S3), note that any optimal $\theta$ satisfies $S_\theta=R_\theta$ and that $S$ is a martingale on $\lb\rho,\theta\rb$; hence $\theta\ge D_\rho$, $S$ is a martingale on $\lb\rho,D_\rho\rb$, and $S_{D_\rho}=R_{D_\rho}$ by right-continuity, so that $D_\rho$ is optimal.
	
	\section{The problem and the parametrisation of the reward}\label{sec:param}
	
	\begin{assumption}\label{ass:reward}
		The reward $X^\G=(X^\G_t)_{t\in[0,T]}$ is a càdlàg $\G$-adapted process such that $\E\big[\sup_{t\le T}|X^\G_t|\big]<\infty$. When $T=\infty$, $X^\G_\infty$ is a given $\cG_\infty$-measurable random variable and the supremum includes $t=\infty$.
	\end{assumption}
	
	\begin{remark}[Finite stopping times]\label{rem:finite}
		In \cite{CA24} the horizon is infinite and the essential supremum runs over finite stopping times. If $T=\infty$ and $X^\G_\infty=\lim_{t\to\infty}X^\G_t$ a.s., both values coincide: for $\theta\in\cT_{\rho,\infty}(\G)$, the times $\theta\wedge n$ are finite and $\E[X^\G_{\theta\wedge n}|\cG_\rho]\to\E[X^\G_\theta|\cG_\rho]$ by dominated convergence. Assumption~\ref{ass:reward} is relaxed in Section~\ref{subsec:relax}.
	\end{remark}
	
	We study the $\G$-Snell envelope $S^\G:=S(X^\G,\G)$, i.e.
	\[
	S^\G_\rho=\esssup_{\theta\in\cT_{\rho,T}(\G)}\E\big[X^\G_\theta\,\big|\,\cG_\rho\big],\qquad \rho\in\cT_{0,T}(\G).
	\]
	In contrast with \cite{CA24}, we do \emph{not} assume that $X^\G$ is stopped at $\tau$, and we make \emph{no} assumption on $\tau$ in Sections~\ref{sec:param} and~\ref{sec:main}.
	
	\subsection{Before $\tau$}
	By \cite[Lemma~4.4]{Jeulin80} (see also \cite[Lemma~B.1]{ACDJ17}) there is an $\F$-optional process $X^\F$ such that $X^\G\1_{\lb0,\tau\llbracket}=X^\F\1_{\lb0,\tau\llbracket}$; then
	\[
	{}^{o,\F}\big(X^\G\1_{\lb0,\tau\llbracket}\big)=G\,X^\F .
	\]
	This optional projection is càdlàg, because $X^\G\1_{\lb0,\tau\llbracket}$ is càdlàg with integrable supremum \cite[Th\'eor\`eme~VI.47]{DM80}.
	
	\subsection{After $\tau$: the product-space reward}
	The following lemma parametrises the reward after $\tau$ by a process on the product space.
	
	\begin{lemma}\label{lem:Yhat}
		Under Assumption~\ref{ass:reward}, there exists an $\hF$-optional process $\widehat Y=(\widehat Y_t(\omega,u))_{t\in[0,T]}$ such that
		\begin{enumerate}[(a)]
			\item for every $(\omega,u)$ with $u\le T$, the path $t\mapsto\widehat Y_t(\omega,u)$ is càdlàg on $[u,T]$ (on $[u,\infty)$ when $T=\infty$);
			\item $X^\G_t=(\widehat Y\circ\iota)_t$ for all $t\in[\tau,T]$, a.s. on $\{\tau\le T\}$;
			\item $\hE\big[\sup_{u\le t\le T}|\widehat Y_t|\,\1_{\{u\le T\}}\big]=\E\big[\sup_{\tau\le t\le T}|X^\G_t|\,\1_{\{\tau\le T\}}\big]<\infty$.
		\end{enumerate}
	\end{lemma}
	
	\begin{proof}
		By \cite[Lemma~B.1(c)]{ACDJ17}, which follows \cite[Proposition~5.3]{Jeulin80}, there exist an $\F$-progressive process $H^{(2)}$ and a $\cB\otimes\cO(\F)$-measurable map $(u,\omega,t)\mapsto H^{(3)}(u,\omega,t)$ such that
		\[
		X^\G\1_{\lb\tau,\infty\llbracket}=H^{(2)}\1_{\lb\tau\rb}+H^{(3)}(\tau,\cdot,\cdot)\1_{\rrbracket\tau,\infty\llbracket}.
		\]
		Set $\widehat Y_t(\omega,u):=H^{(2)}_u(\omega)\1_{\{t=u\}}+H^{(3)}(u,\omega,t)\1_{\{t>u\}}$. The second term is $\hF$-optional since $\cO(\F)\otimes\cB\subset\cO(\hF)$. For the first, $\widehat\vartheta(\omega,u):=u$ is an $\hF$-stopping time, the random variable $(\omega,u)\mapsto H^{(2)}_u(\omega)$ is $\hcF_{\widehat\vartheta}$-measurable because $H^{(2)}$ is progressive, and $\xi\1_{\lb\widehat\vartheta\rb}$ is optional for every $\hcF_{\widehat\vartheta}$-measurable $\xi$. By construction, $X^\G_t=(\widehat Y\circ\iota)_t$ for all $t\in[\tau,\infty)\cap[0,T]$, a.s. on $\{\tau\le T\}$. When $T=\infty$, \cite[Lemma~B.1]{ACDJ17} only covers $t<\infty$; since $\cG_\infty=\cF_\infty\vee\sigma(\tau)$ up to null sets, $X^\G_\infty=\varphi\circ\iota$ a.s. for some $\hcF^0_\infty$-measurable $\varphi$, and we set $\widehat Y_\infty:=\varphi$. Accordingly $h_\infty:=\varphi(\cdot,\infty)$, so that $h_\tau=M_\tau=X^\G_\infty$ on $\{\tau=\infty\}$.
		
		It remains to regularise the paths. Since $\hO$ is not assumed to be a standard Borel space, we avoid any measurability statement on the set of non-càdlàg paths and use the rational times instead. Let $(q_k)_{k\ge1}$ be an enumeration of $\mathbb Q\cap[0,T]\cap[0,\infty)$, together with $T$ when $T<\infty$. For $(\omega,u)$ with $u\le T$, consider the countable set $\mathbb Q_u:=\{u\}\cup\{q_k:\ q_k>u\}$ and the restriction of $s\mapsto\widehat Y_s(\omega,u)$ to $\mathbb Q_u$. Let $C$ be the set of $(\omega,u)$ such that either $u>T$, or $u\le T$ and this restriction is bounded on $\mathbb Q_u\cap[0,n]$ and has finitely many upcrossings of $[a,b]$ on $\mathbb Q_u\cap[0,n]$, for all $n\in\mathbb N$ and all rationals $a<b$. Since the values $\widehat Y_u(\omega,u)$ and $\widehat Y_{q_k}(\omega,u)\1_{\{q_k>u\}}$ are $\hcF_T$-measurable, the number of upcrossings over the first $k$ points of $\mathbb Q_u$ is $\hcF_T$-measurable, and so is its supremum over $k$; hence $C\in\hcF_T$. On $\{\tau\le T\}$, the function $s\mapsto\widehat Y_s(\omega,\tau(\omega))=X^\G_s(\omega)$ is càdlàg on $[\tau,T]\cap[0,\infty)$ for a.e. $\omega$, so that $\iota(\omega)\in C$; by Lemma~\ref{lem:product}(a), $\hP(C)=\PP(\iota^{-1}(C))=1$. For $(\omega,u)\in C$ with $u\le T$, the right limits along $\mathbb Q_u$ exist at every $t\in[u,T)\cap[0,\infty)$ and the left limits exist at every $t\in(u,T]\cap(0,\infty)$ (Doob's regularisation lemma, \cite[Chapitre~VI]{DM80}). We set
		\[
		\bar Y_t(\omega,u):=\lim_{s\downarrow t,\ s\in\mathbb Q_u,\ s>t}\widehat Y_s(\omega,u)\quad\text{for }t\in[u,T)\cap[0,\infty),\qquad \bar Y_T(\omega,u):=\widehat Y_T(\omega,u),
		\]
		we set $\bar Y_t:=\widehat Y_t$ for $t<u$, and $\bar Y_t(\omega,u):=0$ for $t\ge u$ when $(\omega,u)\notin C$. By construction, $t\mapsto\bar Y_t(\omega,u)$ is càdlàg on $[u,T]$ for \emph{every} $(\omega,u)$ with $u\le T$ (on $[u,\infty)$ when $T=\infty$). The process $\bar Y$ is $\hF$-optional. Indeed, for $t\ge u$, $\bar Y_t$ is the limit of $\hcF_s$-measurable variables as $s\downarrow t$, multiplied by $\1_C$; since $\hF$ is right-continuous and $C^c$ is $\hP$-null, $\bar Y_t$ is $\hcF_t$-measurable. Thus $\bar Y\1_{\lb\widehat\vartheta,T\rb}$ is adapted and right-continuous, hence optional, and $\bar Y\1_{\lb0,\widehat\vartheta\llbracket}=\widehat Y\1_{\lb0,\widehat\vartheta\llbracket}$ is optional. Finally, for a.e. $\omega\in\{\tau\le T\}$ and every $t\in[\tau,T)\cap[0,\infty)$, $(\bar Y\circ\iota)_t=\lim_{s\downarrow t,s\in\mathbb Q}X^\G_s=X^\G_t$ by right-continuity of $X^\G$, and $(\bar Y\circ\iota)_T=X^\G_T$. Replacing $\widehat Y$ by $\bar Y$ therefore gives (a) and (b). Property (c) follows from (b) and Lemma~\ref{lem:product}(a) applied to $\xi=\sup_{u\le t\le T}|\widehat Y_t|\1_{\{u\le T\}}$.
	\end{proof}
	
	\subsection{The after-default Snell envelope and the value at default}
	On the product space we consider the càdlàg $\hF$-optional reward
	\begin{equation}\label{eq:Rhat}
		\hR_t(\omega,u):=\widehat Y_t(\omega,u)\,\1_{\{u\le t\}},\qquad t\in[0,T],
	\end{equation}
	which satisfies $\hE[\sup_t|\hR_t|]<\infty$ by Lemma~\ref{lem:Yhat}(c). Its values on $\{t<u\}$ play no role on $\lb u,T\rb$. We denote by
	\[
	\hV:=S(\hR,\hF)\quad\text{(under $\hP$)},\qquad M:=\hV\circ\iota,
	\]
	its Snell envelope on the product space and the pull-back of the latter. The random variable $M_\tau\1_{\{\tau\le T\}}$ is the \emph{value at default}. Since $M\1_{\lb\tau,T\rb}$ is $\G$-optional (Lemma~\ref{lem:product}(c)), \cite[Lemma~B.1(c)]{ACDJ17} provides an $\F$-progressive process $h$ such that
	\[
	h_\tau=M_\tau\quad\text{a.s. on }\{\tau\le T\}.
	\]
	Following \cite{CA24}, we let $h^{op}$ be the $\F$-optional projection of $h$ with respect to the finite measure $\mu:=\PP\otimes dD$ on $\Omega\times(0,T]$, that is the unique (up to $\mu$-null sets) $\F$-optional process with $\E[\int_{(0,T]}H\,h\,dD]=\E[\int_{(0,T]}H\,h^{op}\,dD]$ for all bounded $\F$-optional $H$. We finally define
	\begin{equation}\label{eq:Xtilde}
		\widetilde A_t:=\int_{(0,t]}h^{op}_s\,d\Do_s,\qquad
		\widetilde X_t:={}^{o,\F}\big(X^\G\1_{\lb0,\tau\llbracket}\big)_t+\widetilde A_t,\qquad
		U:=S(\widetilde X,\F).
	\end{equation}
	
	\begin{lemma}\label{lem:integrability}
		$M$ is of class (D) and $\E[|M_\tau|\1_{\{\tau\le T\}}]\le\E[\sup_{t\le T}|X^\G_t|]$. The process $\widetilde A$ has integrable variation, and $\widetilde X$ is càdlàg and of class (D). In particular $U$ is well defined.
	\end{lemma}
	
	\begin{proof}
		Set $\Xi:=\sup_t|\hR_t|$. The Snell envelope satisfies $-\hE[\Xi|\hcF_t]\le\hR_t\le\hV_t\le\hE[\Xi|\hcF_t]$. By Lemma~\ref{lem:product}(d) and right-continuity, $|M|\le N$ up to evanescence, where $N$ is the càdlàg $\HH$-martingale $\E[\Xi\circ\iota|\cH_\cdot]$; hence $M$ is of class (D). Since $\Xi\circ\iota=\sup_{\tau\le t\le T}|X^\G_t|\1_{\{\tau\le T\}}$, optional sampling at $\tau\wedge T$ gives the first estimate. By \eqref{eq:Do} and the definition of $h^{op}$, applied with the bounded integrands $\mathrm{sign}(h^{op})\1_{\{|h^{op}|\le n\}}$ and followed by monotone convergence in $n$,
		\[
		\E\int_{(0,T]}|h^{op}|\,d\Do=\E\int_{(0,T]}h^{op}\,\mathrm{sign}(h^{op})\,dD=\E\int_{(0,T]}h\,\mathrm{sign}(h^{op})\,dD\le\E[|M_\tau|\1_{\{0<\tau\le T\}}]<\infty .
		\]
		Finally, $\widetilde X$ is càdlàg (the optional projection is càdlàg and $\widetilde A$ has finite variation), and for every $\sigma\in\cT_{0,T}(\F)$,
		\[
		|\widetilde X_\sigma|\le\E\Big[\sup_{t\le T}|X^\G_t|+\int_{(0,T]}|h^{op}|\,d\Do\;\Big|\;\cF_\sigma\Big],
		\]
		which shows that $\widetilde X$ is of class (D).
	\end{proof}
	
	\section{Main results for an arbitrary random time}\label{sec:main}
	
	\subsection{After the random time}
	
	\begin{theorem}\label{thm:after}
		Let Assumption~\ref{ass:reward} hold and let $R^\HH:=\hR\circ\iota=X^\G\1_{\lb\tau,T\rb}$.
		\begin{enumerate}[(a)]
			\item $M=\hV\circ\iota$ is the $\HH$-Snell envelope of $R^\HH$.
			\item For every $\G$-stopping time $\rho\le T$,
			\[
			S^\G_\rho=M_\rho\qquad\text{a.s. on }\{\tau\le\rho\}.
			\]
			\item For $\varepsilon>0$ and a $\G$-stopping time $\rho\le T$, the time
			\[
			D^\varepsilon_\rho:=\inf\{s\ge\rho:\ M_s\le X^\G_s+\varepsilon\}\wedge T\ \text{ on }\{\tau\le\rho\},\qquad D^\varepsilon_\rho:=T\ \text{ on }\{\rho<\tau\},
			\]
			is a $\G$-stopping time and $\E[X^\G_{D^\varepsilon_\rho}\,|\,\cG_\rho]\ge M_\rho-\varepsilon$ a.s. on $\{\tau\le\rho\}$.
		\end{enumerate}
	\end{theorem}
	
	\begin{proof}
		(a) By Lemma~\ref{lem:product}(d), $M$ is a càdlàg $\HH$-supermartingale; it dominates $R^\HH$ up to evanescence because $\hV\ge\hR$ up to a $\hP$-evanescent set, and $\iota^{-1}$ maps $\hP$-null sets to $\PP$-null sets. It is of class (D) since $|M|\le N$ as in the proof of Lemma~\ref{lem:integrability}. Hence $M\ge S(R^\HH,\HH)$ by (S1). Conversely, fix $t\in[0,T]$. The family $\{\hE[\hR_{\widehat\vartheta}|\hcF_t]:\widehat\vartheta\in\cT_{t,T}(\hF)\}$ is directed upwards, so there are $\widehat\vartheta_n\in\cT_{t,T}(\hF)$ with $\hV_t=\lim_n\uparrow\hE[\hR_{\widehat\vartheta_n}|\hcF_t]$. By Lemma~\ref{lem:product}(d), $\widehat\vartheta_n\circ\iota\in\cT_{t,T}(\HH)$ and
		\[
		M_t=\lim_n\E\big[R^\HH_{\widehat\vartheta_n\circ\iota}\,\big|\,\cH_t\big]\le S(R^\HH,\HH)_t\quad\text{a.s.}
		\]
		Both processes being càdlàg, they are indistinguishable.
		
		(b) and (c). Let $\rho\le T$ be a $\G$-stopping time and $\theta\in\cT_{\rho,T}(\G)$. Since $\theta$ is an $\HH$-stopping time and $X^\G_\theta=R^\HH_\theta$ on $\{\tau\le\rho\}\in\cG_\rho\subset\cH_\rho$, part (a) and (S1) in $\HH$ give
		\[
		\E[X^\G_\theta\,|\,\cH_\rho]\1_{\{\tau\le\rho\}}=\E[R^\HH_\theta\,|\,\cH_\rho]\1_{\{\tau\le\rho\}}\le M_\rho\1_{\{\tau\le\rho\}}.
		\]
		By Lemma~\ref{lem:product}(c), $M_\rho\1_{\{\tau\le\rho\}}$ is $\cG_\rho$-measurable; conditioning on $\cG_\rho\subset\cH_\rho$ yields $\E[X^\G_\theta|\cG_\rho]\le M_\rho$ on $\{\tau\le\rho\}$, hence $S^\G_\rho\le M_\rho$ there. Next, the process $M\1_{\lb\tau,T\rb}$ is càdlàg and $\G$-adapted (Lemma~\ref{lem:product}(c)), hence $\G$-optional, and $D^\varepsilon_\rho$ is the début after $\rho$ of a $\G$-optional set on the $\cG_\rho$-measurable event $\{\tau\le\rho\}$; it is therefore a $\G$-stopping time. On $\{\tau\le\rho\}$ it coincides with the $\HH$-time of (S2) for the pair $(M,R^\HH)$ started at $\rho$. By (S2) in $\HH$,
		\[
		\E\big[X^\G_{D^\varepsilon_\rho}\,\big|\,\cH_\rho\big]\1_{\{\tau\le\rho\}}\ge\big(\E[M_{D^\varepsilon_\rho}|\cH_\rho]-\varepsilon\big)\1_{\{\tau\le\rho\}}=(M_\rho-\varepsilon)\1_{\{\tau\le\rho\}}.
		\]
		Conditioning on $\cG_\rho$ proves (c), and therefore $S^\G_\rho\ge M_\rho-\varepsilon$ on $\{\tau\le\rho\}$ for every $\varepsilon>0$, which completes (b).
	\end{proof}
	
	\begin{remark}
		Theorem~\ref{thm:after} holds for \emph{every} random time. It shows that, after $\tau$, the agent with information $\G$ does as well as an insider who knows $\tau$ from the beginning: once the default has occurred, $\G$ and $\HH$ coincide, and the problem becomes a classical optimal stopping problem on the product space, with the default date $u$ as a frozen parameter. Whether $\hV$ can be computed with $\F$-observable quantities depends on the law of $\tau$ given $\F$; this is the object of Section~\ref{sec:Jacod}.
	\end{remark}
	
	\subsection{Dynamic programming at the random time}
	
	\begin{theorem}\label{thm:DP}
		Let Assumption~\ref{ass:reward} hold and $t\in[0,T]$. Then, a.s. on $\{t<\tau\}$,
		\begin{equation}\label{eq:DP}
			S^\G_t=\esssup_{\theta\in\cT_{t,T}(\G)}\E\Big[X^\G_\theta\1_{\{\theta<\tau\}}+M_\tau\1_{\{\tau\le\theta\}}\,\Big|\,\cG_t\Big].
		\end{equation}
		In other words, before $\tau$ the problem is equivalent to the optimal stopping of the reward stopped at $\tau$
		\[
		X^{\rm st}:=X^\G\1_{\lb0,\tau\llbracket}+M_\tau\1_{\lb\tau,\infty\llbracket},
		\]
		in which the payoff at $\tau$ is replaced by the value at default.
	\end{theorem}
	
	\begin{proof}
		Let $\rho:=(\tau\wedge T)\vee t$, a $\G$-stopping time with $\rho\ge t$, so that $\cG_t\subset\cG_\rho$. On $\{t<\tau\le T\}$ we have $\rho=\tau$. Fix $\theta\in\cT_{t,T}(\G)$ and set $\Gamma:=\{t<\tau\le\theta\}$. Since $\tau\wedge\theta\le\tau\wedge T\le\rho$, we have $\{\tau\le\theta\}\in\cG_{\tau\wedge\theta}\subset\cG_\rho$, hence $\Gamma\in\cG_\rho$ and $\Gamma\subset\{\tau\le\rho\}$. Moreover $\theta':=\theta\vee\rho\in\cT_{\rho,T}(\G)$ and $\theta'=\theta$ on $\Gamma$.
		
		\emph{Upper bound.} By Theorem~\ref{thm:after}(b) and $M_\rho=M_\tau$ on $\Gamma$,
		\[
		\E[X^\G_\theta\1_\Gamma\,|\,\cG_t]=\E\big[\1_\Gamma\,\E[X^\G_{\theta'}|\cG_\rho]\,\big|\,\cG_t\big]\le\E[\1_\Gamma M_\tau\,|\,\cG_t].
		\]
		Adding $\E[X^\G_\theta\1_{\{\theta<\tau\}}|\cG_t]$ shows that, on $\{t<\tau\}$, $\E[X^\G_\theta|\cG_t]$ is dominated by the conditional expectation in \eqref{eq:DP}.
		
		\emph{Lower bound.} Let $\varepsilon>0$ and $D^\varepsilon_\rho$ be as in Theorem~\ref{thm:after}(c). Define $\bar\theta:=\theta$ on $\{\theta<\tau\}$ and $\bar\theta:=D^\varepsilon_\rho$ on $\{\tau\le\theta\}$. For $s\in[t,T]$,
		\[
		\{\bar\theta\le s\}=\big(\{\theta\le s\}\cap\{\theta<\tau\}\big)\cup\big(\{D^\varepsilon_\rho\le s\}\cap\{\tau\le s\}\cap\{\tau\le\theta\}\big)\in\cG_s,
		\]
		because $D^\varepsilon_\rho\ge\tau$ on $\{\tau\le\theta\}$ and $\{\tau\le\theta\}\cap\{\tau\le s\}\in\cG_s$. Hence $\bar\theta\in\cT_{t,T}(\G)$ and, by Theorem~\ref{thm:after}(c),
		\[
		\E[X^\G_{\bar\theta}|\cG_t]\1_{\{t<\tau\}}\ge\E\big[X^\G_\theta\1_{\{\theta<\tau\}}+(M_\tau-\varepsilon)\1_{\{\tau\le\theta\}}\,\big|\,\cG_t\big]\1_{\{t<\tau\}}.
		\]
		Taking essential suprema and letting $\varepsilon\downarrow0$ gives \eqref{eq:DP}.
	\end{proof}
	
	\subsection{The global representation}
	
	\begin{theorem}\label{thm:main}
		Let Assumption~\ref{ass:reward} hold, and let $M$, $\widetilde A$, $\widetilde X$ and $U$ be defined in Section~\ref{sec:param}. Then
		\begin{equation}\label{eq:main}
			S^\G=\frac{U-\widetilde A}{G}\,\1_{\lb0,\tau\llbracket}+M\,\1_{\lb\tau,T\rb}\qquad\text{up to evanescence on }[0,T].
		\end{equation}
		In particular, for every $t\in[0,T]$, on $\{t<\tau\}$,
		\begin{equation}\label{eq:pre}
			S^\G_t=\frac{1}{G_t}\,\esssup_{\sigma\in\cT_{t,T}(\F)}\E\Big[G_\sigma X^\F_\sigma+\int_{(t,\sigma]}h^{op}_s\,d\Do_s\,\Big|\,\cF_t\Big].
		\end{equation}
		No assumption on $\tau$ (such as $G>0$, immersion or a density hypothesis) is required.
	\end{theorem}
	
	\begin{proof}
		Fix $t\in[0,T]$. On $\{\tau\le t\}$, \eqref{eq:main} is Theorem~\ref{thm:after}(b) with $\rho=t$. On $\{t<\tau\}$ we start from \eqref{eq:DP}. Let $\theta\in\cT_{t,T}(\G)$ and, by Lemma~\ref{lem:key}(b), $\sigma\in\cT_{t,T}(\F)$ with $\sigma\wedge\tau=\theta\wedge\tau$. Then $\{\theta<\tau\}=\{\sigma<\tau\}$, $\theta=\sigma$ on this set, and $\{\tau\le\theta\}=\{\tau\le\sigma\}$. Conversely every $\sigma\in\cT_{t,T}(\F)$ belongs to $\cT_{t,T}(\G)$. Hence the essential supremum in \eqref{eq:DP} may be taken over $\sigma\in\cT_{t,T}(\F)$ with the reward $X^\G_\sigma\1_{\{\sigma<\tau\}}+h_\tau\1_{\{\tau\le\sigma\}}$. By Lemma~\ref{lem:key}(a),
		\[
		\E\big[X^\G_\sigma\1_{\{\sigma<\tau\}}+h_\tau\1_{\{\tau\le\sigma\}}\,\big|\,\cG_t\big]\1_{\{t<\tau\}}
		=\frac{\1_{\{t<\tau\}}}{G_t}\,\E\big[X^\G_\sigma\1_{\{\sigma<\tau\}}+h_\tau\1_{\{t<\tau\le\sigma\}}\,\big|\,\cF_t\big].
		\]
		First, $\E[X^\G_\sigma\1_{\{\sigma<\tau\}}|\cF_\sigma]={}^{o,\F}(X^\G\1_{\lb0,\tau\llbracket})_\sigma=G_\sigma X^\F_\sigma$. Second, for $A\in\cF_t$ the process $\1_A\1_{\rrbracket t,\sigma\rb}$ is bounded and $\F$-optional, so \eqref{eq:Do} and the definition of $h^{op}$ give
		\[
		\E\big[\1_A h_\tau\1_{\{t<\tau\le\sigma\}}\big]=\E\Big[\1_A\int_{(t,\sigma]}h\,dD\Big]=\E\Big[\1_A\int_{(t,\sigma]}h^{op}\,dD\Big]=\E\Big[\1_A\int_{(t,\sigma]}h^{op}\,d\Do\Big].
		\]
		Therefore the conditional expectation above equals $G_t^{-1}\big(\E[\widetilde X_\sigma|\cF_t]-\widetilde A_t\big)$ on $\{t<\tau\}$. The family $\{\E[\widetilde X_\sigma|\cF_t]:\sigma\in\cT_{t,T}(\F)\}$ is directed upwards; along a maximising sequence its supremum is $U_t$, and multiplying an $\cF_t$-measurable essential supremum by the $\cG_t$-measurable factor $\1_{\{t<\tau\}}/G_t$ commutes with the essential supremum. This proves \eqref{eq:pre} and \eqref{eq:main} at the fixed time $t$. Both sides of \eqref{eq:main} are càdlàg: $U$, $\widetilde A$ and $G$ are càdlàg and $G>0$ on $\lb0,\tau\llbracket$ up to evanescence, while $M$ is càdlàg. (Indeed, let $R:=\inf\{t:G_t=0\}$; since $G$ is a non-negative càdlàg supermartingale, $G=0$ on $\lb R,\infty\llbracket$, and $\PP(R<\tau)=\E[{}^{o,\F}(\1_{\lb0,\tau\llbracket})_R\1_{\{R<\infty\}}]=\E[G_R\1_{\{R<\infty\}}]=0$, so that $\tau\le R$ a.s.) Hence they are indistinguishable.
	\end{proof}
	
	\begin{remark}[Structure of the value process]\label{rem:structure}
		\begin{enumerate}[(a)]
			\item Formula \eqref{eq:main} separates three ingredients: the pre-default $\F$-reward $G X^\F$, the after-default problem through $\hV$, and the bridge between them, which is the $\F$-optional value at default $h^{op}$ integrated against the optional trend $\Do$ of $\tau$ (the parametrisation of $\tau$ used in \cite{CDV20}). At $\tau$ the value process jumps to the value at default: $S^\G_\tau=M_\tau=h_\tau$ on $\{\tau\le T\}$.
			\item On $\lb0,\tau\rb$, the process $S^\G$ coincides with the Snell envelope of the stopped reward $X^{\rm st}$ of Theorem~\ref{thm:DP}. If, in addition, $G>0$ and $\tau<\infty$ a.s., the martingale structure of $S^\G$ on $\lb0,\tau\rb$ (in terms of the $\G$-local martingales $\mathcal T(m)$ and $N^\G$ of \cite{ACJ15,CDV20}) follows from \cite[Theorem~3]{CA24} applied to $X^{\rm st}$, with $k^{(pr)}:=h$. In the setting of Section~\ref{sec:Jacod}, $h$ is $\F$-optional; then $k^{(op)}=h$ and the pure default martingale of the second type $k^{(\F)}\bullet D$ of \cite{CA24} vanishes.
		\end{enumerate}
	\end{remark}
	
	\begin{corollary}[The stopped case]\label{cor:stopped}
		If $X^\G$ is stopped at $\tau$, then $M=X^\G_\tau$ on $\lb\tau,T\rb$, the value at default is $X^\G_\tau$, and \eqref{eq:main} reduces to the representation of \cite[Theorem~3(a)]{CA24} (for $T=\infty$, see Remark~\ref{rem:finite}).
	\end{corollary}
	
	\begin{proof}
		If $X^\G=(X^\G)^\tau$, then $R^\HH=X^\G_\tau\1_{\lb\tau,T\rb}$ is constant on $\lb\tau,T\rb$, and its $\HH$-Snell envelope on that interval is $X^\G_\tau$. Theorem~\ref{thm:after}(a) gives $M=X^\G_\tau$ there, so $h_\tau=X^\G_\tau=k^{(pr)}_\tau$ in the notation of \cite{CA24}, and \eqref{eq:pre} is the finite-horizon version of their formula.
	\end{proof}
	
	\subsection{Optimal stopping times}
	
	\begin{proposition}\label{prop:optimal}
		Let Assumption~\ref{ass:reward} hold and $t\in[0,T]$. Define
		\[
		\theta^*_t:=\inf\{s\ge t:\ S^\G_s=X^\G_s\}\wedge T,\qquad
		\sigma^*_t:=\inf\{s\ge t:\ U_s=\widetilde X_s\}\wedge T,\qquad
		\vartheta^*:=\inf\{s\ge\tau:\ M_s=X^\G_s\}\wedge T.
		\]
		Then $\sigma^*_t$ is an $\F$-stopping time, $\vartheta^*$ is a $\G$-stopping time on $\{\tau\le T\}$, and
		\begin{equation}\label{eq:optimal}
			\theta^*_t=\sigma^*_t\,\1_{\{\sigma^*_t<\tau\}}+\vartheta^*\,\1_{\{\tau\le\sigma^*_t\}}\quad\text{on }\{t<\tau\},\qquad
			\theta^*_t=\inf\{s\ge t:\ M_s=X^\G_s\}\wedge T\quad\text{on }\{\tau\le t\}.
		\end{equation}
		Moreover, if the $\G$-problem started at $t$ admits an optimal stopping time, then $\theta^*_t$ is the minimal one. When $T=\infty$, the infima are taken in $[t,\infty]$ with $\inf\emptyset=\infty$, and $\theta^*_t$, $\sigma^*_t$ and $\vartheta^*$ may take the value $\infty$. When $X^\G$ is stopped at $\tau$, $\vartheta^*=\tau$ and $\theta^*_t=\sigma^*_t\wedge\tau$ on $\{t<\tau\}$, which is the identification of the minimal optimal time in \cite[Theorem~4(a)]{CA24} (under Assumption~\ref{ass:reward}, whereas \cite{CA24} only assume class (D)).
	\end{proposition}
	
	\begin{proof}
		By \eqref{eq:main}, for $s<\tau$ we have $S^\G_s=X^\G_s$ iff $U_s-\widetilde A_s=G_sX^\F_s$, i.e. iff $U_s=\widetilde X_s$, since $X^\G_s=X^\F_s$ and ${}^{o,\F}(X^\G\1_{\lb0,\tau\llbracket})_s=G_sX^\F_s$ there. For $s\ge\tau$, $S^\G_s=M_s$. On $\{t<\tau\}$, if the first contact time $\sigma^*_t$ of $U$ and $\widetilde X$ occurs before $\tau$, it is the first contact time of $S^\G$ and $X^\G$; otherwise there is no contact on $[t,\tau)$, and $\theta^*_t$ is the first contact time of $M$ and $X^\G$ after $\tau$. This proves \eqref{eq:optimal}. The minimality statement is (S3). In the stopped case, $M_\tau=X^\G_\tau$ by Corollary~\ref{cor:stopped}, so $\vartheta^*=\tau$.
	\end{proof}
	
	\begin{lemma}[Characterisation of optimal times]\label{lem:charact}
		Let Assumption~\ref{ass:reward} hold and set $\rho_0:=\tau\wedge T$. A time $\theta\in\cT_{0,T}(\G)$ is optimal at time $0$, i.e. $\E[X^\G_\theta|\cG_0]=S^\G_0$ a.s., if and only if the following two conditions hold:
		\begin{enumerate}[(i)]
			\item some (equivalently, every) $\F$-stopping time $\sigma\in\cT_{0,T}(\F)$ with $\sigma\wedge\tau=\theta\wedge\tau$ (Lemma~\ref{lem:key}(b)) satisfies $\E[\widetilde X_\sigma|\cF_0]=U_0$ a.s. on $\{G_0>0\}$;
			\item $\theta$ is optimal for the after-default problem: $\E\big[X^\G_{\theta\vee\rho_0}\,\big|\,\cG_{\rho_0}\big]=M_{\rho_0}$ a.s. on $\{\tau\le\theta\}$.
		\end{enumerate}
	\end{lemma}
	
	\begin{proof}
		Let $\Gamma:=\{\tau\le\theta\}$, so that $\Gamma\in\cG_{\rho_0}$ and $\theta=\theta\vee\rho_0$ on $\Gamma$. By Theorem~\ref{thm:after}(b),
		\[
		\E[X^\G_\theta|\cG_0]=\E\big[X^\G_\theta\1_{\{\theta<\tau\}}+\1_\Gamma\,\E[X^\G_{\theta\vee\rho_0}|\cG_{\rho_0}]\,\big|\,\cG_0\big]
		\le\E\big[X^\G_\theta\1_{\{\theta<\tau\}}+\1_\Gamma M_\tau\,\big|\,\cG_0\big]\le S^\G_0 ,
		\]
		where the last inequality is Theorem~\ref{thm:DP} on $\{0<\tau\}$, and an equality on $\{\tau=0\}$, where both sides equal $M_0$. The gap in the first inequality is the conditional expectation of the non-negative variable $\1_\Gamma(M_\tau-\E[X^\G_{\theta\vee\rho_0}|\cG_{\rho_0}])$; it vanishes if and only if (ii) holds. On $\{0<\tau\}$, the computation of the proof of Theorem~\ref{thm:main} with $t=0$ gives
		\[
		\E\big[X^\G_\theta\1_{\{\theta<\tau\}}+\1_\Gamma M_\tau\,\big|\,\cG_0\big]=\frac{\E[\widetilde X_\sigma|\cF_0]}{G_0},\qquad S^\G_0=\frac{U_0}{G_0}.
		\]
		Hence the gap in the second inequality vanishes if and only if the non-negative $\cF_0$-measurable variable $Z:=U_0-\E[\widetilde X_\sigma|\cF_0]$ vanishes on $\{0<\tau\}$. Since $\E[Z\1_{\{0<\tau\}}]=\E[ZG_0]$, this is equivalent to $Z=0$ on $\{G_0>0\}$, which is (i). The identity above shows that $\E[\widetilde X_\sigma|\cF_0]$ is determined on $\{G_0>0\}$ by $\theta$, which justifies ``equivalently, every''.
	\end{proof}
	
	We call $\vartheta\in\cT_{\rho_0,T}(\G)$ \emph{after-default optimal} if $\E[X^\G_\vartheta|\cG_{\rho_0}]=M_{\rho_0}$ a.s. on $\{\tau\le T\}$, and we denote by $\mathcal O^a$ the set of these times. A time $\widetilde\vartheta\in\mathcal O^a$ is \emph{maximal} if $\vartheta\le\widetilde\vartheta$ on $\{\tau\le T\}$ for every $\vartheta\in\mathcal O^a$. A time $\widetilde\sigma\in\cT_{0,T}(\F)$ is the \emph{maximal optimal time of the $\F$-problem} if $\E[\widetilde X_{\widetilde\sigma}|\cF_0]=U_0$ and $\sigma\le\widetilde\sigma$ for every $\sigma\in\cT_{0,T}(\F)$ with $\E[\widetilde X_\sigma|\cF_0]=U_0$. Maximal optimal times of the $\G$-problem are defined in the same way.
	
	\begin{proposition}[Maximal optimal times]\label{prop:maximal}
		Let Assumption~\ref{ass:reward} hold.
		\begin{enumerate}[(a)]
			\item If the $\F$-problem has a maximal optimal time $\widetilde\sigma$ and the after-default problem has a maximal optimal time $\widetilde\vartheta$, then
			\[
			\widetilde\theta:=\widetilde\sigma\,\1_{\{\widetilde\sigma<\tau\}}+\widetilde\vartheta\,\1_{\{\tau\le\widetilde\sigma\}}
			\]
			is the maximal optimal time of the $\G$-problem.
			\item Conversely, assume that $T<\infty$, that $G_t>0$ for all $t\in[0,T]$ and that $\mathcal O^a\neq\emptyset$. If the $\G$-problem has a maximal optimal time $\widetilde\theta^\G$, then the $\F$-problem has a maximal optimal time $\widetilde\sigma$, and $\widetilde\theta^\G\wedge\tau=\widetilde\sigma\wedge\tau$.
		\end{enumerate}
	\end{proposition}
	
	\begin{proof}
		For $\sigma\in\cT_{0,T}(\F)$ and $\vartheta\in\cT_{\rho_0,T}(\G)$, the time $\theta:=\sigma\1_{\{\sigma<\tau\}}+\vartheta\1_{\{\tau\le\sigma\}}$ is a $\G$-stopping time (same argument as for $\bar\theta$ in the proof of Theorem~\ref{thm:DP}), and $\theta\wedge\tau=\sigma\wedge\tau$.
		
		(a) By Lemma~\ref{lem:charact}, $\widetilde\theta$ is optimal: (i) holds with $\sigma=\widetilde\sigma$, and (ii) holds because $\widetilde\theta=\widetilde\vartheta$ on $\{\tau\le\widetilde\theta\}=\{\tau\le\widetilde\sigma\}$. Let $\theta$ be optimal and $\sigma$ as in Lemma~\ref{lem:charact}(i). Set $\sigma':=\sigma$ on $\{G_0>0\}$ and $\sigma':=\widetilde\sigma$ on $\{G_0=0\}\in\cF_0$; then $\sigma'$ is optimal for the $\F$-problem, so $\sigma'\le\widetilde\sigma$. On $\{\theta<\tau\}\subset\{G_0>0\}$ we have $\theta=\sigma\le\widetilde\sigma$, hence $\theta\le\widetilde\theta$ (if $\widetilde\sigma\ge\tau$, then $\widetilde\theta=\widetilde\vartheta\ge\tau>\theta$). On $\{\tau\le\theta\}$, consider $\vartheta:=(\theta\vee\rho_0)\1_{\{\tau\le\theta\}}+\widetilde\vartheta\1_{\{\theta<\tau\}}$. Since $\{\tau\le\theta\}\in\cG_{\rho_0}$, $\vartheta\in\cT_{\rho_0,T}(\G)$, and by (ii), $\widetilde\vartheta\in\mathcal O^a$ and the locality of conditional expectations, $\vartheta\in\mathcal O^a$. Hence $\theta=\vartheta\le\widetilde\vartheta$ on $\{\tau\le\theta\}$. Moreover $\widetilde\sigma\ge\sigma'\ge\tau$ there (on $\{G_0=0\}$ we have $\tau=0$ a.s.), so $\widetilde\theta=\widetilde\vartheta\ge\theta$.
		
		(b) Let $\sigma^\F\in\cT_{0,T}(\F)$ with $\sigma^\F\wedge\tau=\widetilde\theta^\G\wedge\tau$. By Lemma~\ref{lem:charact}(i) and $G_0>0$, $\sigma^\F$ is optimal for the $\F$-problem. Let $\sigma$ be another optimal time of the $\F$-problem and $\vartheta\in\mathcal O^a$. The time $\theta:=\sigma\1_{\{\sigma<\tau\}}+\vartheta\1_{\{\tau\le\sigma\}}$ is optimal by Lemma~\ref{lem:charact}, hence $\theta\le\widetilde\theta^\G$. On $\{\sigma<\tau\}$ we get $\sigma\le\widetilde\theta^\G$. If $\widetilde\theta^\G<\tau$, then $\widetilde\theta^\G=\sigma^\F$; otherwise $\sigma^\F\ge\tau>\sigma$. In both cases $\1_{\{\sigma<\tau\}}\le\1_{\{\sigma\le\sigma^\F\}}$. Taking $\cF_\sigma$-conditional expectations gives $G_\sigma\le\1_{\{\sigma\le\sigma^\F\}}$, and $G_\sigma>0$ yields $\sigma\le\sigma^\F$. Hence $\widetilde\sigma:=\sigma^\F$ is the maximal optimal time of the $\F$-problem.
	\end{proof}
	
	\begin{remark}\label{rem:maximal-stopped}
		Let $X^\G$ be stopped at $\tau$ and, as in \cite{CA24}, restrict the stopping times to $\cT_{0,\tau\wedge T}(\G)$; since $X^{\rm st}=X^\G$ is constant after $\tau$, this does not change $S^\G$ on $\lb0,\tau\wedge T\rb$. For $\theta$ in this class, $\theta\vee\rho_0=\rho_0$ and $M_{\rho_0}=X^\G_\tau$ on $\{\tau\le T\}$, so condition (ii) of Lemma~\ref{lem:charact} is automatic, and the only after-default time is $\rho_0$. Lemma~\ref{lem:charact} and the proof of Proposition~\ref{prop:maximal} therefore go through verbatim for the restricted class, with $\widetilde\vartheta=\rho_0$, and give $\widetilde\theta^\G=\widetilde\sigma\1_{\{\widetilde\sigma<\tau\}}+\rho_0\1_{\{\tau\le\widetilde\sigma\}}=\widetilde\sigma\wedge\tau$, which is \cite[Theorem~4(b)]{CA24} (for $T<\infty$; when $T=\infty$ the comparison argument of part (b), like the one of \cite{CA24}, only applies on $\{\sigma<\infty\}$). Without the restriction, every time in $\lb\rho_0,T\rb$ is after-default optimal, and the maximal $\G$-optimal time is $\widetilde\sigma\1_{\{\widetilde\sigma<\tau\}}+T\1_{\{\tau\le\widetilde\sigma\}}$.
		
		In the stopped case, Lemma~\ref{lem:charact} also gives the existence statement of \cite[Theorem~4(a)]{CA24}: condition (ii) always holds, so if $G_0>0$ the $\G$-problem has an optimal time if and only if the $\F$-problem with reward $\widetilde X$ has one ($\theta$ optimal yields $\sigma$ optimal, and $\sigma$ optimal yields $\sigma\wedge\tau$ optimal).
	\end{remark}
	
	\subsection{Semimartingale structure of the value process}\label{subsec:decomp}
	
	We now describe the risks contained in $S^\G$, before and after $\tau$. Let $m:=G+\Do$ (a BMO $\F$-martingale) and, when $G>0$, let us recall the $\G$-local martingales of \cite{ACJ15,CDV20,CA24}:
	\[
	\mathcal T(L):=L^\tau-\widetilde G^{-1}\1_{\rrbracket0,\tau\rb}\bullet[L,m],\qquad
	N^\G:=D-\widetilde G^{-1}\1_{\rrbracket0,\tau\rb}\bullet\Do .
	\]
	For an $\F$-local martingale $L$, $\mathcal T(L)$ is a $\G$-local martingale when $G>0$ \cite[Theorem~1 and Remark~1]{CA24}; we use the same formula for $\F$-semimartingales $L$. The process $N^\G$ is a $\G$-martingale with integrable variation, and $K\bullet N^\G$ is a $\G$-local martingale (a pure default martingale of the first type) for every $K\in\mathcal I^o_{loc}(N^\G,\G)$ \cite[Theorems~2.3 and~2.11]{CDV20}. If $k$ is $\F$-progressive with $\E[k_\tau|\cF_\tau]=0$ on $\{\tau<\infty\}$, where $\cF_\tau$ is generated by the values at $\tau$ of $\F$-optional processes, then $k\bullet D$ is a pure default martingale of the second type \cite[Theorem~2.12]{CDV20}. Integrals with respect to $N^\G$ are understood \emph{pathwise}, as Lebesgue--Stieltjes integrals. The following lemma shows that, for $\F$-optional integrands, these pathwise integrals are $\G$-local martingales as soon as their variation is locally integrable. They then coincide with the optional stochastic integrals of \cite{CDV20}. In particular, the membership of an integrand in $\mathcal I^o_{loc}(N^\G,\G)$ is obtained \emph{after} the integral has been defined, and there is no circularity.
	
	\begin{lemma}\label{lem:optint}
		Let $K$ be an $\F$-optional process such that $\int_{(0,t]}|K_s|\1_{\{s\le\tau\}}\,|dN^\G_s|<\infty$ a.s. for every $t\in[0,T]\cap[0,\infty)$, and let $X:=K\1_{\rrbracket0,\tau\rb}\bullet N^\G$ be the pathwise integral. If the variation of $X$ is $\G$-locally integrable, then $X$ is a $\G$-local martingale. It is purely discontinuous with jumps $K\Delta N^\G\1_{\rrbracket0,\tau\rb}$, and hence it coincides with the optional stochastic integral of $K\1_{\rrbracket0,\tau\rb}$ with respect to $N^\G$ in the sense of \cite{CDV20}; moreover $K\1_{\rrbracket0,\tau\rb}\in\mathcal I^o_{loc}(N^\G,\G)$.
	\end{lemma}
	
	\begin{proof}
		Recall that $\widetilde G=G+\Delta\Do$ and that $\widetilde G_\tau>0$ a.s. on $\{\tau<\infty\}$ \cite{Jeulin80,AJ17}. As a measure on $(0,T]$,
		\[
		dN^\G=\Big(1-\frac{\Delta\Do_\tau}{\widetilde G_\tau}\Big)\delta_\tau-\widetilde G^{-1}\1_{(0,\tau)}\,d\Do=\frac{G_\tau}{\widetilde G_\tau}\,\delta_\tau-\widetilde G^{-1}\1_{(0,\tau)}\,d\Do,
		\]
		and the two terms are mutually singular, so that
		\[
		|dN^\G|=(G_\tau/\widetilde G_\tau)\,\delta_\tau+\widetilde G^{-1}\1_{(0,\tau)}\,d\Do .
		\]
		Let $(\rho_n)$ be $\G$-stopping times increasing to $T$ such that the variation of $X$ on $(0,\rho_n]$ is integrable, and let $H$ be a bounded $\G$-predictable process vanishing outside $\rrbracket0,\rho_n\rb$. There is a bounded $\F$-predictable process $H'$ with $H\1_{\rrbracket0,\tau\rb}=H'\1_{\rrbracket0,\tau\rb}$ \cite[Lemma~4.4]{Jeulin80}. Then $\Phi:=H'K\,G/\widetilde G$ is $\F$-optional, and \eqref{eq:Do} (applied to $|\Phi|$ and then to $\Phi$) gives
		\[
		\E\Big[H_\tau K_\tau\frac{G_\tau}{\widetilde G_\tau}\1_{\{0<\tau\le T\}}\Big]=\E\int_{(0,T]}\Phi\,dD=\E\int_{(0,T]}H'K\frac{G}{\widetilde G}\,d\Do .
		\]
		The left-hand side is finite by the choice of $\rho_n$. On the other hand, since $G={}^{o,\F}(\1_{\lb0,\tau\llbracket})$ and $\Do$ is $\F$-optional,
		\[
		\begin{aligned}
			\E\int_{(0,T]}H\,K\,\widetilde G^{-1}\1_{(0,\tau)}\,d\Do&=\E\int_{(0,T]}H'K\,\widetilde G^{-1}\1_{\lb0,\tau\llbracket}\,d\Do\\
			&=\E\int_{(0,T]}H'K\frac{G}{\widetilde G}\,d\Do .
		\end{aligned}
		\]
		Hence $\E\int H\,dX=0$ for all such $H$, i.e. the $\G$-compensator of $X$ vanishes on $\lb0,\rho_n\rb$. Thus $X$ is a $\G$-local martingale. It has finite variation, so it is purely discontinuous, with jumps $K\Delta N^\G\1_{\rrbracket0,\tau\rb}$. The optional stochastic integral of \cite{CDV20} is the unique purely discontinuous $\G$-local martingale with jumps $K\Delta N^\G\1_{\rrbracket0,\tau\rb}-{}^{p,\G}(K\Delta N^\G\1_{\rrbracket0,\tau\rb})$, and the predictable projection vanishes because ${}^{p,\G}(\Delta X)=0$. Finally, $\big(\sum K^2(\Delta N^\G)^2\1_{\rrbracket0,\tau\rb}\big)^{1/2}\le\int|K|\1_{\rrbracket0,\tau\rb}|dN^\G|$ is locally integrable.
	\end{proof}
	
	Finally, let
	\[
	U=U_0+M^U-A^U,\qquad \hV=\hV_0+\widehat N-\widehat A
	\]
	be the Doob--Meyer decompositions of the class (D) supermartingales $U$ (in $\F$) and $\hV$ (in $(\hF,\hP)$), with $M^U$, $\widehat N$ uniformly integrable martingales and $A^U$, $\widehat A$ predictable, non-decreasing and integrable.
	
	\begin{theorem}\label{thm:decomp}
		Let Assumption~\ref{ass:reward} hold, assume that $G_t>0$ for all $t\in[0,T]\cap[0,\infty)$, and set $L:=U-\widetilde A$. Then, up to evanescence on $[0,T]\cap[0,\infty)$,
		\begin{align}
			S^\G=S^\G_0
			&+\frac{\1_{\rrbracket0,\tau\rb}}{G_-}\bullet\mathcal T(M^U)
			-\frac{L_-}{G_-^2}\1_{\rrbracket0,\tau\rb}\bullet\mathcal T(m)
			+\Big(h^{op}-\frac{L}{G}\Big)\1_{\rrbracket0,\tau\rb}\bullet N^\G
			+(h-h^{op})\bullet D \notag\\
			&+\1_{\rrbracket\tau,T\rb}\bullet(\widehat N\circ\iota)
			-\frac{\1_{\rrbracket0,\tau\rb}}{G_-}\bullet\mathcal T(A^U)
			-\1_{\rrbracket\tau,T\rb}\bullet(\widehat A\circ\iota). \label{eq:decomp}
		\end{align}
		Moreover:
		\begin{enumerate}[(a)]
			\item $\mathcal T(M^U)$ and $\mathcal T(m)$ are $\G$-local martingales (pure financial risk and correlation risk); $h^{op}\bullet N^\G$ is a $\G$-martingale with integrable variation; $(h-h^{op})\bullet D$ is a pure default martingale of the second type; and the pathwise integral $(L/G)\1_{\rrbracket0,\tau\rb}\bullet N^\G$ is a pure default local martingale of the first type, with $L/G\in\mathcal I^o_{loc}(N^\G,\G)$ (Lemma~\ref{lem:optint}). Moreover $G_-^{-1}\1_{\rrbracket0,\tau\rb}\bullet\mathcal T(A^U)=\widetilde G^{-1}\1_{\rrbracket0,\tau\rb}\bullet A^U$ is non-decreasing with integrable total mass.
			\item On $\rrbracket\tau,T\rb$, $\widehat N\circ\iota$ is a $\G$-martingale and $\widehat A\circ\iota$ is $\G$-predictable and non-decreasing: after $\tau$ the risk is entirely carried by the product-space martingale $\widehat N$.
			\item When $T=\infty$, \eqref{eq:decomp} describes $S^\G$ on $[0,\infty)$; at the terminal point, $S^\G_\infty=X^\G_\infty$, and the possible jump $S^\G_{\infty-}-S^\G_\infty\ge0$ (Section~\ref{sec:setting}) is not decomposed.
			\item If $A^U$ is continuous, then $\frac{\1_{\rrbracket0,\tau\rb}}{G_-}\bullet\mathcal T(A^U)=\frac{\1_{\rrbracket0,\tau\rb}}{G_-}\bullet A^U$ is continuous and non-decreasing, and \eqref{eq:decomp} is the canonical ($\G$-Doob--Meyer) decomposition of $S^\G$.
		\end{enumerate}
	\end{theorem}
	
	\begin{proof}
		\emph{Before $\tau$.} By Theorem~\ref{thm:main}, $S^\G\1_{\lb0,\tau\llbracket}=(L/G)\1_{\lb0,\tau\llbracket}$ and $S^\G_\tau=h_\tau$ on $\{\tau\le T\}$. Since $G>0$, \cite[Lemma~4, (29)]{CA24} applies to the $\F$-semimartingale $L$ (the identity is pathwise, the last integral being a Lebesgue--Stieltjes integral):
		\[
		\frac{L}{G}\1_{\lb0,\tau\llbracket}=\frac{L_0}{G_0}\1_{\{\tau>0\}}-\frac{L_-}{G_-^2}\1_{\rrbracket0,\tau\rb}\bullet\mathcal T(m)+\frac{1}{G_-}\1_{\rrbracket0,\tau\rb}\bullet\mathcal T(L)-\frac{L}{G}\1_{\rrbracket0,\tau\rb}\bullet N^\G .
		\]
		Moreover $h_\tau\1_{\lb\tau,\infty\llbracket}=h\bullet D$ on $(0,T]$, and by definition of $N^\G$,
		\[
		h\bullet D=h^{op}\bullet N^\G+\widetilde G^{-1}\1_{\rrbracket0,\tau\rb}\bullet\widetilde A+(h-h^{op})\bullet D .
		\]
		By linearity, $\mathcal T(L)=\mathcal T(M^U)-\mathcal T(A^U)-\mathcal T(\widetilde A)$. Since $\widetilde A$ has finite variation, $[\widetilde A,m]=\Delta m\bullet\widetilde A$ with $\Delta m=\widetilde G-G_-$, so that on $\rrbracket0,\tau\rb$
		\[
		\frac{1}{G_-}\bullet\mathcal T(\widetilde A)=\frac{1}{G_-}\Big(1-\frac{\widetilde G-G_-}{\widetilde G}\Big)\bullet\widetilde A=\widetilde G^{-1}\bullet\widetilde A .
		\]
		Thus the terms in $\widetilde A$ cancel, and adding up gives \eqref{eq:decomp} on $\lb0,\tau\rb$, with $S^\G_0=(U_0/G_0)\1_{\{\tau>0\}}+M_0\1_{\{\tau=0\}}$.
		
		\emph{After $\tau$.} By Theorem~\ref{thm:main}, $S^\G=M=\hV\circ\iota$ on $\lb\tau,T\rb$, so
		$S^\G-S^\G_\tau=\1_{\rrbracket\tau,T\rb}\bullet(\widehat N\circ\iota)-\1_{\rrbracket\tau,T\rb}\bullet(\widehat A\circ\iota)$ there. By Lemma~\ref{lem:product}(d), $\widehat N\circ\iota$ is an $\HH$-martingale. For $\G$-stopping times $\tau\vee s\le\rho_1\le\rho_2\le T$, conditioning first on $\cH_{\rho_1}\supset\cG_{\rho_1}$ shows that $\1_{\rrbracket\tau,T\rb}\bullet(\widehat N\circ\iota)$ is a $\G$-martingale; it is $\G$-adapted by Lemma~\ref{lem:product}(c). The process $\widehat A\circ\iota$ is $\HH$-predictable, since the pull-back of an $\hF$-predictable process is $\HH$-predictable (check it on the generators $\1_{\rrbracket\widehat\vartheta,\infty\llbracket}$). If $Y$ is $\HH$-adapted and left-continuous, then $Y\1_{\rrbracket\tau,\infty\llbracket}$ is $\G$-adapted (Lemma~\ref{lem:product}(c)) and left-continuous; hence $\1_{\rrbracket\tau,T\rb}\bullet(\widehat A\circ\iota)$ is $\G$-predictable. This proves \eqref{eq:decomp} and (b).
		
		(a) The first claims are recalled above. The process $h^{op}\bullet N^\G$ has integrable variation, because $\E\int|h^{op}|\,|dN^\G|\le\E\int|h^{op}|\,dD+\E\int\widetilde G^{-1}\1_{\rrbracket0,\tau\rb}|h^{op}|\,d\Do=2\,\E\int|h^{op}|\,dD<\infty$. Here we used that the $\F$-optional projection of $\1_{\rrbracket0,\tau\rb}$ is $\widetilde G$, together with Lemma~\ref{lem:integrability}. Next, $\E[(h-h^{op})_\tau|\cF_\tau]=0$ by \cite[Proposition~2.19]{CDV20} and the definition of $h^{op}$. Next, $[A^U,m]=\Delta m\bullet A^U$ with $\Delta m=\widetilde G-G_-$, so, as for $\widetilde A$, $G_-^{-1}\1_{\rrbracket0,\tau\rb}\bullet\mathcal T(A^U)=\widetilde G^{-1}\1_{\rrbracket0,\tau\rb}\bullet A^U$. It is non-decreasing, and since $A^U$ is $\F$-optional and $\widetilde G={}^{o,\F}(\1_{\rrbracket0,\tau\rb})$, $\E\int_{(0,T]}\widetilde G^{-1}\1_{\rrbracket0,\tau\rb}\,dA^U=\E\int_{(0,T]}\1_{\{\widetilde G>0\}}\,dA^U\le\E[A^U_T]<\infty$. Finally, since $G>0$ and $G$ is a non-negative supermartingale, $G_->0$; hence $G_-^{-1}$ and $L_-/G_-^2$ are predictable and locally bounded. Consequently every term of \eqref{eq:decomp} other than $(L/G)\1_{\rrbracket0,\tau\rb}\bullet N^\G$ is a special $\G$-semimartingale (a local martingale or a process with integrable variation), and so is $S^\G$, a supermartingale of class (D). Here $(L/G)\1_{\rrbracket0,\tau\rb}\bullet N^\G$ is defined pathwise; it is finite, because, on $[0,t]$ with $t<\infty$, $G$ is bounded away from $0$ (as $G>0$ and $G_->0$), $L$ is bounded, and $N^\G$ has finite variation. By \eqref{eq:decomp}, it is a special semimartingale of finite variation, so its variation is locally integrable. Lemma~\ref{lem:optint} then shows that it is a $\G$-local martingale and that $L/G\in\mathcal I^o_{loc}(N^\G,\G)$. The same lemma, applied with $K=h^{op}$, shows that $h^{op}\bullet N^\G$ is a local martingale; having integrable variation, it is a martingale.
		
		(c) is a statement on the scope of \eqref{eq:decomp}, which was proved on $[0,T]\cap[0,\infty)$.
		
		(d) If $A^U$ is continuous, it does not charge the countably many graphs of stopping times exhausting the jumps of $m$, so $\widetilde G^{-1}\bullet A^U=G_-^{-1}\bullet A^U$ on $\rrbracket0,\tau\rb$, which is $\G$-predictable. By (b), $\1_{\rrbracket\tau,T\rb}\bullet(\widehat A\circ\iota)$ is $\G$-predictable, and by (a) all the other terms of \eqref{eq:decomp} are $\G$-local martingales. Hence \eqref{eq:decomp} is the canonical decomposition.
	\end{proof}
	
	\begin{remark}
		Theorem~\ref{thm:decomp} extends \cite[Theorem~3(a), formula (25)]{CA24} to rewards that are not stopped at $\tau$. Three new features appear. First, the default-time contribution $\widetilde A$ disappears from the decomposition. Second, the integrand of the pure default martingale of the first type is $h^{op}-L/G$, i.e. the jump from the pre-default value $L/G$ to the value at default. Third, a new martingale $\widehat N$ carries the risk after $\tau$. In the stopped case, $\hV$ is constant on $\lb u,T\rb$, so $\widehat N=\widehat A=0$ after $u$.
	\end{remark}
	
	\subsection{Relaxing the integrability assumption}\label{subsec:relax}
	
	\begin{assumption}\label{ass:reward-weak}
		The reward $X^\G$ is càdlàg, $\G$-adapted (with a $\cG_\infty$-measurable $X^\G_\infty$ when $T=\infty$), and $\E[\sup_{t\le T}(X^\G_t)^-]<\infty$. No integrability is assumed on the positive part.
	\end{assumption}
	
	Under Assumption~\ref{ass:reward-weak}, the conditional expectations $\E[X^\G_\theta|\cG_\rho]$ are well defined with values in $(-\infty,+\infty]$, and so are the essential suprema $S^\G_\rho$. Let $X^{\G,n}:=X^\G\wedge n$. Then $X^{\G,n}$ satisfies Assumption~\ref{ass:reward}, and we denote by $\hV^n,M^n,h^n,h^{op,n},U^n$ the objects of Section~\ref{sec:param} associated with it. Since $h^n$ is only determined at $\tau$ and $h^{op,n}$ only $\mu$-a.e., we replace $h^n$ by $\max_{k\le n}h^k$ and $h^{op,n}$ by $\max_{k\le n}h^{op,k}$, which are still versions of the same objects. All these sequences are then non-decreasing in $n$ (up to null sets), and we set
	\[
	\hV:=\lim_n\uparrow\hV^n,\quad M:=\lim_n\uparrow M^n,\quad h:=\lim_n\uparrow h^n,\quad h^{op}:=\lim_n\uparrow h^{op,n},
	\]
	with values in $(-\infty,+\infty]$. For each $t$, $\hV_t$ is the essential supremum over $\cT_{t,T}(\hF)$ of $\hE[\hR_{\widehat\vartheta}|\hcF_t]$.
	
	\begin{theorem}\label{thm:relax}
		Under Assumption~\ref{ass:reward-weak}, Theorem~\ref{thm:after}(b), Theorem~\ref{thm:DP} and formula \eqref{eq:pre} hold, the latter in the form
		\[
		S^\G_t=\frac{\1_{\{t<\tau\}}}{G_t}\,\esssup_{\sigma\in\cT_{t,T}(\F)}\E\Big[G_\sigma X^\F_\sigma+\int_{(t,\sigma]}h^{op}_s\,d\Do_s\,\Big|\,\cF_t\Big]+\1_{\{\tau\le t\}}M_t,\qquad t\in[0,T].
		\]
		In particular this holds for every non-negative càdlàg reward, without any integrability condition.
	\end{theorem}
	
	\begin{proof}
		Let $\Xi^-:=\sup_t(X^\G_t)^-$, which is integrable. For every stopping time $\theta$, $X^{\G,n}_\theta\uparrow X^\G_\theta$ and $X^{\G,n}_\theta\ge-\Xi^-$, so the conditional monotone convergence theorem gives $\E[X^{\G,n}_\theta|\cG_\rho]\uparrow\E[X^\G_\theta|\cG_\rho]$. The same holds on the product space and for the conditional expectations appearing in \eqref{eq:DP} and \eqref{eq:pre}, all integrands being bounded below by $-\E[\Xi^-|\cdot\,]$-type integrable variables; for $h^{op,n}$ we use the monotone convergence theorem for the $\mu$-conditional expectation given $\cO(\F)$, with the lower bound $h^{op,1}$, which is $\mu$-integrable by Lemma~\ref{lem:integrability} applied to $X^{\G,1}$. Since an increasing limit of essential suprema is the essential supremum of the increasing limits,
		\[
		\lim_n\uparrow\esssup_{\theta}\E[X^{\G,n}_\theta|\cG_\rho]=\esssup_{\theta}\lim_n\uparrow\E[X^{\G,n}_\theta|\cG_\rho],
		\]
		each identity proved under Assumption~\ref{ass:reward} for $X^{\G,n}$ passes to the limit.
	\end{proof}

	\subsection{The integrability setting and the probability $\widetilde Q$ of \cite{CA24}}\label{subsec:CA}
	
	The before-$\tau$ part of our results only uses Theorem~\ref{thm:DP}, whose proof involves conditional expectations and no class (D) property before $\tau$. This allows us to transfer to non-stopped rewards the remaining results of \cite{CA24}, under their own assumptions. Throughout this subsection we assume, as in \cite[(11)]{CA24}, that $G_t>0$ for all $t\in[0,\infty)$ and $\tau<\infty$ a.s., and we let $X^\G$ be càdlàg and $\G$-adapted. When $T<\infty$ we extend $X^\G$ by $X^\G_t:=X^\G_T$ for $t>T$.
	
	\begin{assumption}\label{ass:CA}
		\begin{enumerate}[(i)]
			\item (Before $\tau$, as in \cite[Theorem~3]{CA24}.) $\sup_{s\le\cdot}|X^\G_s|$ is $\G$-locally integrable, and either $X^\G\ge0$ or $\E[\sup_{t\le T}(X^\G_t)^+]<\infty$.
			\item (After $\tau$.) Either $X^\G$ is constant on $\lb\tau,T\rb$ and $\E\big[|X^\G_\tau|\1_{\{\tau\le T\}}\big]<\infty$, or $\E\big[\sup_{\tau\le t\le T}|X^\G_t|\1_{\{\tau\le T\}}\big]<\infty$.
		\end{enumerate}
	\end{assumption}
	
	Under (ii), the product-space reward $\hR$ of \eqref{eq:Rhat} has an integrable supremum (or is constant on $\lb u,T\rb$), so $\hV$, $M$, $h$ and $h^{op}$ are defined as in Section~\ref{sec:param}. If $X^\G$ is constant after $\tau$, then $M=X^\G_\tau$ on $\lb\tau,T\rb$, and the integrability of $X^\G_\tau\1_{\{\tau\le T\}}$ required in (ii) makes $h=X^\G_\tau$ integrable for the measure $\mu$ of Section~\ref{sec:param}, so that $h^{op}$ is defined there. This integrability does not follow from (i), even for a continuous non-positive reward that is constant after $\tau$. For instance, let $T<\infty$, let $Z$ be a positive, finite, $\cF_0$-measurable variable with $\E[Z]=\infty$, let $\tau$ be exponential and independent of $\cF_\infty$, and let $X^\G_t:=-Z(t\wedge\tau)$. Then $X^\G$ is continuous, $(X^\G)^+=0$, $\sup_{s\le\cdot}|X^\G_s|$ is $\G$-locally integrable (use the $\G$-stopping times $T\1_{\{Z\le n\}}$), and $X^\G$ is constant after $\tau$; but $\E[|M_\tau|\1_{\{\tau\le T\}}]=\E[Z]\,\E[\tau\1_{\{\tau\le T\}}]=\infty$. Generalised or localised optional projections could be used in such cases; we do not pursue this here. Let
	\[
	X^{\rm st}:=X^\G\1_{\lb0,\tau\llbracket}+M_\tau\1_{\lb\tau,\infty\llbracket}
	\]
	be the stopped reward of Theorem~\ref{thm:DP}. We apply the results of \cite{CA24} to $(X^{\rm st})^T$, whose parameters in the sense of \cite[Theorem~2]{CA24} are $(X^\F)^T$ and $k^{(pr)}:=h\1_{\rrbracket0,T\rb}+X^\F_T\1_{\rrbracket T,\infty\llbracket}$. On $\lb0,\tau\wedge T\rb$ the extra pieces play no role. Indeed, for $t>T$ the corresponding $\F$-reward equals $\widetilde A_T+X^\F_T\big(G_t+\Do_t-\Do_T\big)=\widetilde A_T+\E[X^\G_T\1_{\{\tau>T\}}\,|\,\cF_t]$, a uniformly integrable martingale on $[T,\infty)$; hence its $\F$-Snell envelope coincides on $[0,T]$ with $U$, and the terms in $D$ and $N^\G$ after $T$ vanish on $\lb0,\tau\wedge T\rb$. We also recall from \cite[(12)--(14)]{CA24} the processes $\widetilde{\mathcal E}:=\mathcal E(-\widetilde G^{-1}\bullet\Do)$, $\widetilde Z:=1/\mathcal E(G_-^{-1}\bullet m)$ and, for $T<\infty$, the probability $\widetilde Q$ given by $d\widetilde Q/d\PP:=\widetilde Z_{T\wedge\tau}$, which we consider on $\cG_T$ (the density is $\cG_{T\wedge\tau}$-measurable).
	
	\begin{theorem}\label{thm:CA}
		Let Assumption~\ref{ass:CA} hold.
		\begin{enumerate}[(a)]
			\item Theorem~\ref{thm:after}(b) and Theorem~\ref{thm:DP} hold, with conditional expectations taking values in $[-\infty,\infty)$ under the alternative $\E[\sup(X^\G)^+]<\infty$. Consequently, on $\lb0,\tau\rb$, $S^\G$ coincides with the $\G$-Snell envelope of $X^{\rm st}$, and it is given by \cite[Theorem~3(a), formula (25)]{CA24} applied to $X^{\rm st}$, i.e. with $(X^\F,k^{(pr)},k^{(op)},k^{(\F)})$ replaced by $(X^\F,h,h^{op},h-h^{op})$. On $\lb\tau,T\rb$, $S^\G=M$.
			\item Let $T<\infty$ and assume (i) and (ii) under $\widetilde Q$ (i.e. with $\E$ replaced by $\E^{\widetilde Q}$). Then the $(\G,\widetilde Q)$-Snell envelope $S^{\G,\widetilde Q}$ of $X^\G$ satisfies $S^{\G,\widetilde Q}=M$ on $\lb\tau,T\rb$; on $\lb0,\tau\wedge T\rb$ it is given by \cite[Theorem~3(b), formula (26)]{CA24} applied to $X^{\rm st}$, namely
			\[
			S^{\G,\widetilde Q}=\frac{\widetilde S^\F}{\widetilde{\mathcal E}^T}\big(\1_{\lb0,\tau\llbracket}\big)^T+(h-h^{op})\bullet D^T+\Big(h^{op}-\frac{h^{op}\bullet\widetilde{\mathcal E}}{\widetilde{\mathcal E}}\Big)\bullet(N^\G)^T\quad\text{on }\lb0,\tau\wedge T\rb,
			\]
			where $\widetilde S^\F$ is the $(\F,\PP)$-Snell envelope of $(X^\F\widetilde{\mathcal E}-h^{op}\bullet\widetilde{\mathcal E})^T$.
		\end{enumerate}
	\end{theorem}
	
	\begin{proof}
		(a) Under Assumption~\ref{ass:CA}(ii), Theorem~\ref{thm:after} applies verbatim; if $X^\G$ is constant after $\tau$, its conclusions are trivial with $M=X^\G_\tau$. The proof of Theorem~\ref{thm:DP} only uses Theorem~\ref{thm:after}(b)--(c) and the tower property of conditional expectations, which remains valid for variables whose positive part is integrable (or which are non-negative). Hence \eqref{eq:DP} holds. It states that $S^\G$ coincides on $\lb0,\tau\rb$ with the Snell envelope of the stopped reward $X^{\rm st}$, whose payoff at $\tau$ is $k^{(pr)}_\tau:=h_\tau=M_\tau$. The process $X^{\rm st}$ satisfies the assumptions of \cite[Theorem~3(a)]{CA24}. Indeed $\sup_{s\le\cdot}|X^{\rm st}_s|\le\sup_{s\le\cdot}|X^\G_s|+|M_\tau|\1_{\lb\tau,\infty\llbracket}$, with $\E|M_\tau|\1_{\{\tau\le T\}}<\infty$ by Lemma~\ref{lem:integrability}, or by Assumption~\ref{ass:CA}(ii) in the constant case, where $M_\tau=X^\G_\tau$. Likewise $(X^{\rm st})^+\le\sup_t(X^\G_t)^++|M_\tau|$, and $X^{\rm st}\ge0$ if $X^\G\ge0$. Their theorem gives the representation on $\lb0,\tau\rb$, and Theorem~\ref{thm:after}(b) gives $S^\G=M$ after $\tau$.
		
		(b) Since $\widetilde Z_{T\wedge\tau}$ is $\cG_\rho$-measurable on $\{\tau\le\rho\}$ for every $\G$-stopping time $\rho\le T$, and strictly positive there, Bayes' formula gives $\E^{\widetilde Q}[\xi|\cG_\rho]=\E[\xi|\cG_\rho]$ on $\{\tau\le\rho\}$ for every $\xi$ that is non-negative or quasi-integrable under both measures (generalised conditional expectations). Since (ii) holds under both measures, Theorem~\ref{thm:after} applies under $\PP$ and under $\widetilde Q$, and the two after-default values coincide: the after-default value under $\widetilde Q$ is $M$, and the $\varepsilon$-optimal times of Theorem~\ref{thm:after}(c) are the same. The proof of Theorem~\ref{thm:DP} therefore applies under $\widetilde Q$: before $\tau$, $S^{\G,\widetilde Q}$ is the $(\G,\widetilde Q)$-Snell envelope of $(X^{\rm st})^T$. The formula then follows from \cite[Theorem~3(b)]{CA24}, applied to $(X^{\rm st})^T$ with $k^{(pr)}=h$.
	\end{proof}
	
	\begin{remark}
		Theorem~\ref{thm:CA} relies on \cite[Theorem~3]{CA24}: in the stopped case ($M=X^\G_\tau$, $h=k^{(pr)}$) it reduces to that theorem. Its content is the extension of \cite[Theorem~3]{CA24}, under both of their integrability alternatives and under $\widetilde Q$, to rewards that are not stopped at $\tau$.
	\end{remark}
	
	\begin{remark}[Comparison with \cite{CA24}]\label{rem:comparison}
		Let $X^\G$ be stopped at $\tau$, so that $M=X^\G_\tau$ on $\lb\tau,T\rb$ and $h=k^{(pr)}$.
		\begin{itemize}
			\item \cite[Theorem~2]{CA24}: the existence of the parametrisation $(X^\F,k^{(pr)})$ is the before-$\tau$ part of Section~\ref{sec:param} (same source, \cite{Jeulin80,ACDJ17}). Its uniqueness and properties (a)--(e) are neither reproved nor needed.
			\item \cite[Theorem~3(a)]{CA24}: under Assumption~\ref{ass:reward} (or for $X^\G\ge0$, by Theorem~\ref{thm:relax}), Corollary~\ref{cor:stopped} gives \eqref{eq:main}. If $G>0$, applying \cite[Lemma~4, (29)]{CA24} to $L=\widetilde A$ and using $G_-^{-1}\bullet\mathcal T(\widetilde A)=\widetilde G^{-1}\bullet\widetilde A$ and $h\bullet D=h^{op}\bullet N^\G+\widetilde G^{-1}\1_{\rrbracket0,\tau\rb}\bullet\widetilde A+(h-h^{op})\bullet D$ (proof of Theorem~\ref{thm:decomp}), we get on $\lb0,\tau\wedge T\rb$
			\[
			S^\G=\frac{U}{G}\1_{\lb0,\tau\llbracket}+\frac{\widetilde A_-}{G_-^2}\1_{\rrbracket0,\tau\rb}\bullet\mathcal T(m)+(h-h^{op})\bullet D+\Big(h^{op}+\frac{\widetilde A}{G}\Big)\1_{\rrbracket0,\tau\rb}\bullet N^\G,
			\]
			which is \cite[(25)]{CA24} with $S^\F=U$. Under their weaker integrability alternative we do not reprove the result: Theorem~\ref{thm:CA}(a) uses it.
			\item \cite[Theorem~3(b)]{CA24} is used, not reproved, in Theorem~\ref{thm:CA}(b).
			\item \cite[Theorem~4(a)]{CA24}: the minimal optimal time and the existence equivalence are recovered by Proposition~\ref{prop:optimal} and Remark~\ref{rem:maximal-stopped}, under Assumption~\ref{ass:reward} instead of their class (D) condition.
			\item \cite[Theorem~4(b)]{CA24} is recovered by Remark~\ref{rem:maximal-stopped}, under Assumption~\ref{ass:reward} and for $T<\infty$.
		\end{itemize}
		Thus, in the stopped case, \cite[Theorems~3(a), 4(a) and 4(b)]{CA24} are recovered with new proofs under our integrability assumption, while Theorem~\ref{thm:CA} extends \cite[Theorem~3]{CA24}, in its full generality, to non-stopped rewards. Except for Proposition~\ref{prop:maximal}(b), Theorem~\ref{thm:decomp} and Theorem~\ref{thm:CA}, which use $G>0$ as in \cite{CA24}, our results hold without the assumptions $G>0$ and $\tau<\infty$.
	\end{remark}

	\section{Jacod's absolute continuity hypothesis}\label{sec:Jacod}
	
	In this section the objects of Theorem~\ref{thm:main} are made $\F$-observable.
	
	\begin{assumption}[Jacod's hypothesis]\label{ass:J}
		Let $\eta$ be the law of $\tau$. For every $t\in[0,T]$ (including $t=\infty$ when $T=\infty$), the $\cF_t$-conditional law of $\tau$ is absolutely continuous with respect to $\eta$. Moreover, the after-default reward admits a parametrisation $X^\G_t=Y_t(\tau)$, $t\in[\tau,T]$, a.s. on $\{\tau\le T\}$, by a $\cB\otimes\cO(\F)$-measurable map $(u,\omega,t)\mapsto Y_t(\omega,u)$ such that $Y(u)$ is càdlàg on $[u,T]$ for every $u$.
	\end{assumption}
	
	\begin{remark}
		The second part of Assumption~\ref{ass:J} is a mild regularity requirement. The process $\widehat Y$ of Lemma~\ref{lem:Yhat} gives a family $Y(u):=\widehat Y(\cdot,u)$ of $\F$-optional processes, and \cite[Remarque~1 after Proposition~3]{SY78} provides an indistinguishable $\cB\otimes\cO(\F)$-measurable version. By Lemma~\ref{lem:Bayes} below (applied on $\cF_t\otimes\cB$ for rational $t$), for $\eta$-a.e.\ $u$ the paths of $Y(u)$ are a.s.\ càdlàg on $[u,t]$ whenever $p_t(u)>0$, i.e.\ on $[u,R(u)\wedge T)$. When $p>0$ (Jacod's equivalence hypothesis), the paths are therefore càdlàg on $[u,T]$ for $\eta$-a.e.\ $u$, and \cite[Lemme~1]{SY78} gives the required version after an $\eta$-null modification. In general, the assumption only concerns the behaviour of $Y(u)$ at $R(u)$.
	\end{remark}
	
	By \cite[Proposition~4.17]{AJ17} there is a non-negative $\cO(\F)\otimes\cB$-measurable map $(\omega,t,u)\mapsto p_t(\omega,u)$, càdlàg in $t$, such that $(p_t(u))_{t}$ is an $\F$-martingale for every $u$ and $\PP(\tau\in du\,|\,\cF_t)=p_t(u)\,\eta(du)$. Let
	\[
	R(u):=\inf\{t\ge0:\ p_t(u)=0\ \text{or}\ p_{t-}(u)=0\}\qquad(\inf\emptyset=\infty).
	\]
	By definition, $p(u)>0$ and $p_-(u)>0$ on $\lb0,R(u)\llbracket$; since $p(u)$ is a non-negative càdlàg martingale, $p(u)=0$ on $\lb R(u),\infty\llbracket$ \cite[Chapitre~VI]{DM80}. The extinction may be continuous ($p_{R(u)-}(u)=0$) or occur by a jump ($p_{R(u)-}(u)>0=p_{R(u)}(u)$). For instance, let $B$ be a Bernoulli variable with parameter $1/2$, let $\F$ be the completed filtration generated by the process $B\1_{[1,\infty)}$, and let $\tau:=2+B$. Then $p_t(2)=1$ for $t<1$ and $p_t(2)=2\1_{\{B=0\}}$ for $t\ge1$, so that on $\{B=1\}$ the density $p(2)$ jumps to $0$ at $R(2)=1$, with $p_{R(2)-}(2)=1$. In all cases $R(\tau)=\infty$ a.s. \cite[(4.10)]{AJ17}. When $T=\infty$, the density $p_\infty(u)$ of the $\cF_\infty$-conditional law closes the martingale $p(u)$, i.e. $p_t(u)=\E[p_\infty(u)|\cF_t]$ for $\eta$-a.e. $u$. We shall use the extinction times only through the following two facts. First, for every $u$, $Z(u)$ and its Snell envelope vanish on $\lb R(u),T\rb$ (see \eqref{eq:Zu} below), whether the extinction is continuous or by a jump. Second, since $p_T(u)=0$ on $\{R(u)\le T\}$,
	\begin{equation}\label{eq:noext}
		\hP\big(R(u)\le T\big)+\hP\big(p_T(u)=0\big)=\int\E\big[p_T(u)\big(\1_{\{R(u)\le T\}}+\1_{\{p_T(u)=0\}}\big)\big]\,\eta(du)=0,
	\end{equation}
	by Lemma~\ref{lem:Bayes} below. Thus, $\hP$-a.s., $p(u)$ and $p_-(u)$ do not vanish on $[0,T]\cap[0,\infty)$ and $p_T(u)>0$ (also for $T=\infty$, where $\{R(u)=\infty,\ p_\infty(u)=0\}$ may be non-empty). Moreover, by \cite[Proposition~5.26 and Corollary~5.27]{AJ17},
	\begin{equation}\label{eq:G-J}
		G_t=\int_{(t,\infty]}p_t(u)\,\eta(du),\qquad \Do_t=\int_{(0,t]}p_u(u)\,\eta(du).
	\end{equation}
	The $\F$-martingale $m=G+\Do$ is continuous when all $\F$-martingales are continuous, for instance in a Brownian filtration, but not in general under Assumption~\ref{ass:J}. With $B$ and $\F$ as above, let $\tau:=\frac12\1_{\{B=0\}}+2\1_{\{B=1\}}$; the conditional laws of $\tau$ are absolutely continuous with respect to its (discrete) law, $G_{1-}=1/2$, $G_1=\1_{\{B=1\}}$ and $\Delta\Do_1=0$, so that $\Delta m_1=\1_{\{B=1\}}-1/2\neq0$. No continuity of $m$ is used in this paper.
	
	\begin{lemma}\label{lem:Bayes}
		Under Assumption~\ref{ass:J}, $\hP(d\omega,du)=p_T(\omega,u)\,\PP(d\omega)\,\eta(du)$ on $\cF_T\otimes\cB$. For every non-negative or $\hP$-integrable $\cF_r\otimes\cB$-measurable $\xi$ and $0\le s\le r\le T$,
		\begin{equation}\label{eq:Bayes}
			\hE[\xi\,|\,\hcF_s](\omega,u)=\frac{\E[\xi(u)\,p_r(u)\,|\,\cF_s](\omega)}{p_s(\omega,u)}\qquad\hP\text{-a.s.},
		\end{equation}
		where the numerator is an $\cF_s\otimes\cB$-measurable version of the conditional expectation \cite[Lemma~3]{SY78}. Moreover, a set $N\in\cF_T\otimes\cB$ is $\hP$-null as soon as its sections $N_u$ are $\PP$-null for $\eta$-a.e. $u$.
	\end{lemma}
	
	\begin{proof}
		For $A\in\cF_T$ and $B\in\cB$, $\hP(A\times B)=\E[\1_A\PP(\tau\in B|\cF_T)]=\int_B\E[\1_Ap_T(u)]\eta(du)$, which is the first claim. For \eqref{eq:Bayes} it suffices, by a monotone class argument, to test against $\1_{A\times B}$ with $A\in\cF_s$, $B\in\cB$. On the one hand, $\hE[\xi\1_{A\times B}]=\int_B\E[\1_A\xi(u)p_T(u)]\eta(du)=\int_B\E[\1_A\xi(u)p_r(u)]\eta(du)$, since $p(u)$ is a martingale and $\xi(u)$ is $\cF_r$-measurable. On the other hand, denoting by $\zeta(u)$ the right-hand side of \eqref{eq:Bayes},
		\[
		\hE[\zeta\1_{A\times B}]=\int_B\E\big[\1_A\zeta(u)p_T(u)\big]\eta(du)=\int_B\E\big[\1_A\zeta(u)p_s(u)\big]\eta(du)=\int_B\E\big[\1_A\E[\xi(u)p_r(u)|\cF_s]\big]\eta(du).
		\]
		Here we used that $\E[\xi(u)p_r(u)|\cF_s]=0$ on $\{p_s(u)=0\}$, because $p_r(u)=0$ there. The two expressions coincide. The last claim follows from $\hP(N)=\int\E[\1_{N_u}p_T(u)]\eta(du)$.
		
		Two points remain. First, \cite[Lemme~3]{SY78} requires $\E|\xi(u)p_r(u)|<\infty$ for \emph{every} $u$. For $\hP$-integrable $\xi$ this holds for $\eta$-a.e.\ $u$, and we set $\xi(u):=0$ on the exceptional set $B_0$; this changes $\xi$ only on $\Omega\times B_0$, which is $\hP$-null since $\eta(B_0)=0$. Second, the argument above identifies the conditional expectation given $\hcF^0_s\vee\widehat{\mathcal N}$, where $\widehat{\mathcal N}$ denotes the $\hP$-null sets, whereas $\hcF_s=\bigcap_{s'>s}(\hcF^0_{s'}\vee\widehat{\mathcal N})$. Let $s<r$ (for $s=r$ both sides equal $\xi$). By \cite[Proposition~3, Remarque~1 and Lemme~1]{SY78} we may choose a version of $(s,\omega,u)\mapsto\E[\xi(u)p_r(u)|\cF_s](\omega)$ that is $\cO(\F)\otimes\cB$-measurable and càdlàg in $s$ for every $u$; denote by $\zeta_s$ the corresponding right-hand side of \eqref{eq:Bayes}. For $s<s'\le r$ the first part gives $\hE[\xi\,|\,\hcF^0_{s'}\vee\widehat{\mathcal N}]=\zeta_{s'}$. Moreover, by \eqref{eq:noext} (whose proof only uses the first claim of the present lemma), $p(u)>0$ on $[0,T]$ $\hP$-a.s., and $\zeta$ is $\hP$-a.s.\ right-continuous. Letting $s'\downarrow s$, Lévy's downward theorem gives $\hE[\xi|\hcF_s]=\lim_{s'\downarrow s}\zeta_{s'}=\zeta_s$ $\hP$-a.s. Since $\zeta_s$ is $\hcF^0_s\vee\widehat{\mathcal N}$-measurable, this also shows that $\hcF_s=\hcF^0_s\vee\widehat{\mathcal N}$.
	\end{proof}
	
	From now on the after-default reward is given in $\F$-terms: we may and do take $\widehat Y_t(\omega,u)=Y_t(\omega,u)$, with $Y$ as in Assumption~\ref{ass:J}. By Lemma~\ref{lem:Yhat}(c) and Lemma~\ref{lem:Bayes},
	\begin{equation}\label{eq:int-u}
		\int\E\Big[\sup_{u\le t\le T}|Y_t(u)|\,p_T(u)\Big]\1_{\{u\le T\}}\,\eta(du)<\infty,
	\end{equation}
	and, modifying $Y$ on an $\eta$-null set of parameters (which does not change $X^\G$ up to evanescence, since $\PP(\tau\in N)=\eta(N)$), we assume that the integrand in \eqref{eq:int-u} is finite for every $u$. For $u\in[0,T]$ we introduce the $\F$-adapted càdlàg reward
	\begin{equation}\label{eq:Zu}
		Z_t(u):=Y_t(u)\,p_t(u)\,\1_{\{u\le t\}},\qquad t\in[0,T].
	\end{equation}
	It is of class (D): for $\sigma\in\cT_{0,T}(\F)$, $|Z_\sigma(u)|\le\E[\sup_{u\le s\le T}|Y_s(u)|p_T(u)\,|\,\cF_\sigma]$.
	
	\begin{lemma}[A measurable family of Snell envelopes]\label{lem:SY}
		There exists a $\cB\otimes\cO(\F)$-measurable map $(u,\omega,t)\mapsto S^a_t(\omega,u)$, càdlàg in $t$, such that, for every $u\in[0,T]$, $S^a(u)$ is the $\F$-Snell envelope of $Z(u)$ on $[0,T]$. Moreover, for every $t$, $S^a_t(u)=\lim_n\uparrow S^{n}_t(u)$ a.s., where $S^n(u)$ is the Snell envelope of $Z(u)$ over the stopping times with values in $\{t\}\cup\{k2^{-n}T:\ k2^{-n}T>t\}$.
	\end{lemma}
	
	\begin{proof}
		Fix $t$ and $n$, and let $t<t_1<\dots<t_m=T$ be the dyadic points of order $n$ after $t$ (when $T=\infty$, we use the points $k2^{-n}\le n$ followed by $t_m=\infty$). The discrete Snell envelope is given by the backward recursion
		\[
		S^n_{t_m}(u)=Z_T(u),\qquad S^n_{t_k}(u)=\max\big(Z_{t_k}(u),\E[S^n_{t_{k+1}}(u)|\cF_{t_k}]\big),\qquad S^n_t(u)=\max\big(Z_t(u),\E[S^n_{t_1}(u)|\cF_t]\big).
		\]
		Each step involves a conditional expectation of an integrable $\cF_{t_{k+1}}\otimes\cB$-measurable map, for which an $\cF_{t_k}\otimes\cB$-measurable version exists \cite[Lemma~3]{SY78}. Hence $(\omega,u)\mapsto S^n_t(\omega,u)$ can be chosen $\cF_t\otimes\cB$-measurable. The sequence $(S^n_t(u))_n$ is non-decreasing (nested grids) and bounded by the Snell envelope $S_t(u)$. Given $\vartheta\in\cT_{t,T}(\F)$, let $\vartheta_n$ be the smallest grid point of order $n$ above $\vartheta$; then $\vartheta_n\downarrow\vartheta$, $Z_{\vartheta_n}(u)\to Z_\vartheta(u)$ by right-continuity and in $L^1$ by class (D), so $\lim_nS^n_t(u)\ge\E[Z_\vartheta(u)|\cF_t]$. Thus $H_t(\omega,u):=\limsup_nS^n_t(\omega,u)$ is $\cF_t\otimes\cB$-measurable and $H_t(\cdot,u)=S_t(u)$ a.s. for each $(t,u)$. Since each $S(u)$ is càdlàg (S1), \cite[Lemme~1]{SY78} provides a measurable map, càdlàg in $t$ and indistinguishable from $S(u)$ for every $u$, and \cite[Remarque~1 after Proposition~3]{SY78} gives a $\cB\otimes\cO(\F)$-measurable version.
	\end{proof}
	
	\begin{theorem}\label{thm:Jacod}
		Let Assumptions~\ref{ass:reward} and~\ref{ass:J} hold, and let $S^a$ be given by Lemma~\ref{lem:SY}. Then:
		\begin{enumerate}[(a)]
			\item $\hV=S^a/p$ up to a $\hP$-evanescent set; consequently
			\[
			M_t=\frac{S^a_t(\tau)}{p_t(\tau)}\quad\text{on }\lb\tau,T\rb .
			\]
			In words: after default, the value equals the $\F$-Snell envelope of the density-weighted reward $Y(u)p(u)$, divided by the density, and evaluated at $u=\tau$.
			\item The process $h_t:=S^a_t(t)/p_t(t)$ is $\F$-optional and $h_\tau=M_\tau$ on $\{\tau\le T\}$; hence $h^{op}=h$, and
			\begin{equation}\label{eq:Atilde-J}
				\widetilde A_t=\int_{(0,t]}S^a_u(u)\,\eta(du),\qquad
				\widetilde X_t=G_tX^\F_t+\int_{(0,t]}S^a_u(u)\,\eta(du).
			\end{equation}
			\item Consequently, for every $t\in[0,T]$,
			\[
			S^\G_t=\frac{\1_{\{t<\tau\}}}{G_t}\Big(U_t-\int_{(0,t]}S^a_u(u)\,\eta(du)\Big)+\1_{\{\tau\le t\}}\frac{S^a_t(\tau)}{p_t(\tau)},
			\]
			where $U$ is the $\F$-Snell envelope of $\widetilde X$ in \eqref{eq:Atilde-J}, and all quantities are $\F$-observable functionals evaluated at $u=\tau$.
		\end{enumerate}
	\end{theorem}
	
	\begin{proof}
		(a) Set $W:=S^a/p$ (with $0/0=0$). By \eqref{eq:noext}, $\hP$-a.s. $p(u)>0$ and $p_-(u)>0$ on $[0,T]\cap[0,\infty)$ and $p_T(u)>0$, so $W$ is $\hP$-a.s. càdlàg. At an extinction time $R(u)\le T$, which is $\hP$-negligible, both $S^a(u)$ and $p(u)$ vanish, and the convention $0/0=0$ gives $W(u)=0$ on $\lb R(u),T\rb$.
		
		\emph{Step 1: $W\ge\hV$.} For $s\le r$, Lemma~\ref{lem:Bayes} and the supermartingale property of $S^a(u)$ give, $\hP$-a.s.,
		\[
		\hE[W_r|\hcF_s](u)=\frac{\E[S^a_r(u)\1_{\{p_r(u)>0\}}|\cF_s]}{p_s(u)}=\frac{\E[S^a_r(u)|\cF_s]}{p_s(u)}\le W_s(u).
		\]
		Here we used that $\{p_r(u)=0\}=\{R(u)\le r\}$, that $Z(u)=0$ on $[r,T]$ there, and hence that $S^a_r(u)=0$ there. The inequality holds for each $u$ outside a $\PP$-null set, hence $\hP$-a.s. by Lemma~\ref{lem:Bayes}. Moreover $W\ge\hR$: for $t\ge u$, $S^a_t(u)\ge Z_t(u)=Y_t(u)p_t(u)$, while for $t<u$, $S^a_t(u)\ge Z_t(u)=0=\hR_t$. The process $W$ is of class (D) under $\hP$. Indeed $|Z_s(u)|\le\E[\Xi(u)p_T(u)|\cF_s]$ with $\Xi(u):=\sup_{u\le s\le T}|Y_s(u)|\1_{\{u\le T\}}$, so that $|S^a_t(u)|\le\E[\Xi(u)p_T(u)|\cF_t]$, and Lemma~\ref{lem:Bayes} gives $|W_t|\le\hE[\Xi\,|\,\hcF_t]$, a uniformly integrable càdlàg $\hP$-martingale by Lemma~\ref{lem:Yhat}(c). Hence $W$ is a càdlàg $\hF$-supermartingale dominating $\hR$, and $\hV\le W$ by (S1).
		
		\emph{Step 2: $W\le\hV$.} Fix $t$ and $n$, and let $\hV^n_t$ be the discrete Snell envelope on the product space over the grid of Lemma~\ref{lem:SY}, i.e. the backward recursion with $\hE[\cdot|\hcF_\cdot]$ and the reward $\hR$. By Lemma~\ref{lem:Bayes} and induction along the grid, $\hV^n_{t_k}=S^n_{t_k}/p_{t_k}$ $\hP$-a.s. Indeed, $\hR_{t_k}=Z_{t_k}/p_{t_k}$ and $\hE[S^n_{t_{k+1}}/p_{t_{k+1}}|\hcF_{t_k}]=\E[S^n_{t_{k+1}}|\cF_{t_k}]/p_{t_k}$; the same holds at $t$. Since grid-valued $\F$-stopping times are $\hF$-stopping times, $\hV^n_t\le\hV_t$. Letting $n\to\infty$ in Lemma~\ref{lem:SY} gives $W_t\le\hV_t$ $\hP$-a.s. for each $t$, and right-continuity concludes.
		
		The formula for $M$ follows from $M=\hV\circ\iota=W\circ\iota$ up to evanescence (Lemma~\ref{lem:product}(a)) and $p_t(\tau)>0$ on $[0,T]$.
		
		(b) The diagonal of a $\cB\otimes\cO(\F)$-measurable map is $\F$-optional. This is a monotone class argument starting from $g(\omega,t)k(u)$, whose diagonal is $g(\omega,t)k(t)$. Hence $(\omega,t)\mapsto S^a_t(\omega,t)$ and $(\omega,t)\mapsto p_t(\omega,t)$ are $\F$-optional, and so is $h$. By (a), $h_\tau=M_\tau$. Since $h$ is $\F$-optional, $h^{op}=h$ $\mu$-a.e. By \eqref{eq:G-J}, $h\,d\Do_u=h_u\,p_u(u)\,\eta(du)=S^a_u(u)\,\eta(du)$; on $\{p_u(u)=0\}$ both sides vanish because then $Z(u)=0$ on $[u,T]$ and $S^a_u(u)=0$. Finally ${}^{o,\F}(X^\G\1_{\lb0,\tau\llbracket})=GX^\F$.
		
		(c) This is Theorem~\ref{thm:main} combined with (a) and (b).
	\end{proof}
	
	\begin{corollary}[Independent random time]\label{cor:indep}
		If $\tau$ is independent of $\cF_T$, then $p\equiv1$, $G_t=\eta((t,\infty])$ is deterministic and $\Do_t=\eta((0,t])$. Then $S^a(u)$ is the $\F$-Snell envelope of $Y(u)\1_{\{u\le\cdot\}}$ under $\PP$, and
		\[
		S^\G_t=\frac{\1_{\{t<\tau\}}}{\eta((t,\infty])}\esssup_{\sigma\in\cT_{t,T}(\F)}\E\Big[\eta((\sigma,\infty])X^\F_\sigma+\int_{(t,\sigma]}S^a_u(u)\,\eta(du)\,\Big|\,\cF_t\Big]+\1_{\{\tau\le t\}}S^a_t(\tau).
		\]
	\end{corollary}
	
	\begin{corollary}[Immersion]\label{cor:immersion}
		Assume, in addition to Assumption~\ref{ass:J}, that for $\eta$-a.e.\ $u$, $p_t(u)=p_u(u)$ for all $t\ge u$. By \cite[Proposition~5.28]{AJ17}, this is equivalent to the immersion of $\F$ in $\G$: there the condition reads ``for each $t$, $p_t(u)=p_u(u)$ for $\eta$-a.e.\ $u<t$'', and the two forms are equivalent by taking rational $t$ and using right-continuity. Assume moreover that $\E[\sup_{u\le t\le T}|Y_t(u)|]<\infty$ for every $u\in[0,T]$, and let $S^{(u)}$ be the $\F$-Snell envelope under $\PP$ of the \emph{unweighted} after-default reward $Y(u)$ on $[u,T]$, chosen $\cB\otimes\cO(\F)$-measurable in $(u,\omega,t)$ (Lemma~\ref{lem:SY} with $p\equiv1$). Then $S^a_t(u)=p_u(u)S^{(u)}_t$ for $t\ge u$, the after-default value is $M_t=S^{(\tau)}_t$ on $\lb\tau,T\rb$, and one may take
		\[
		h_t=S^{(t)}_t,\qquad \widetilde A_t=\int_{(0,t]}S^{(u)}_u\,d\Do_u .
		\]
		In particular the after-default problem is a classical $\F$-optimal stopping problem with the default date as a frozen parameter, and no change of measure is needed.
	\end{corollary}
	
	\begin{proof}
		For $t\ge u$, $Z_t(u)=p_u(u)Y_t(u)$, where $p_u(u)\ge0$ is $\cF_u\subset\cF_t$-measurable. It can therefore be factored out of the conditional expectations and of the essential supremum defining the Snell envelope on $[u,T]$, and $S^a_t(u)=p_u(u)S^{(u)}_t$ for $t\ge u$; both sides vanish on $\{p_u(u)=0\}$. Since $p_\tau(\tau)>0$ a.s. by \eqref{eq:noext}, Theorem~\ref{thm:Jacod}(a) gives $M=S^{(\tau)}$ on $\lb\tau,T\rb$. The process $t\mapsto S^{(t)}_t$ is $\F$-optional (diagonal of a $\cB\otimes\cO(\F)$-measurable map) and equals $M_\tau$ at $t=\tau$, so it is a version of $h$. Finally $S^{(u)}_u\,d\Do_u=S^{(u)}_u\,p_u(u)\,\eta(du)=S^a_u(u)\,\eta(du)$ by \eqref{eq:G-J}, and \eqref{eq:Atilde-J} gives the formula for $\widetilde A$.
	\end{proof}
	
	\begin{remark}[The set where the density vanishes\footnote{The author gratefully acknowledges Professor \textbf{Youssef Ouknine} for identifying the counterexample presented in this work.}]\label{rem:density-zero}
		The process $S^a(u)/p_u(u)$, set equal to $0$ on $\{p_u(u)=0\}$, coincides with $S^{(u)}$ on $\{p_u(u)>0\}$, but it is the Snell envelope of $Y(u)\1_{\{p_u(u)>0\}}$, not of $Y(u)$. The two processes differ in general on $\{p_u(u)=0\}$, which may have positive probability. For instance, in the Cox model of Section~\ref{sec:RBSDE} with $\lambda_t=\1_{\{W_t>0\}}$ ($d=1$) and the reward $X^\G\equiv1$, one has $Y(u)\equiv1$, $S^{(u)}\equiv1$, while $S^a_t(u)/p_u(u)=\1_{\{W_u>0\}}$ for $t\ge u$. This discrepancy does not affect $S^\G$, since only the value at $u=\tau$ matters and $p_\tau(\tau)>0$ a.s. However, only the unweighted envelope $S^{(u)}$ can be identified with the solution of a reflected BSDE with obstacle $Y(u)$ (Corollary~\ref{cor:RBSDE}). For this reason, Corollary~\ref{cor:immersion} uses $S^{(u)}$.
	\end{remark}

	\section{Intensity models and reflected BSDEs}\label{sec:RBSDE}
	
	In this section $T<\infty$. Let $W$ be a $d$-dimensional Brownian motion and let $\F$ be its completed natural filtration. Let $\lambda$ be a non-negative, bounded, $\F$-progressive process, $\Lambda_t:=\int_0^t\lambda_s\,ds$, and let $\tau:=\inf\{t\ge0:\Lambda_t\ge\mathcal E\}$, where $\mathcal E$ is a standard exponential random variable independent of $\cF_\infty$ (Cox model). Then $G_t=e^{-\Lambda_t}$, $\F$ is immersed in $\G$, the first part of Assumption~\ref{ass:J} holds with $\eta(du)=\E[\lambda_ue^{-\Lambda_u}]\,du$ on $(0,\infty)$ (and an atom of mass $\E[e^{-\Lambda_\infty}]$ at $\infty$, which plays no role since $T<\infty$) and $p_t(u)=\lambda_ue^{-\Lambda_u}/\E[\lambda_ue^{-\Lambda_u}]$ for $u\le t$ \cite[Section~2.3]{AJ17}, and $\Do_t=\int_0^t\lambda_se^{-\Lambda_s}\,ds$.
	
	\begin{corollary}\label{cor:RBSDE}
		In the Cox model above, let Assumption~\ref{ass:reward} and the second part of Assumption~\ref{ass:J} hold, assume that $X^\F$ is continuous with $\E[\sup_{t\le T}|X^\F_t|^2]<\infty$, that $\E[\sup_{u\le t\le T}|Y_t(u)|]<\infty$ for every $u\in[0,T]$, and that the value at default $h_t=S^{(t)}_t$ of Corollary~\ref{cor:immersion}, where $S^{(u)}$ is the Snell envelope of the unweighted reward $Y(u)$, satisfies $\E\int_0^T|h_t|^2dt<\infty$. Let $(\mathcal Y,\mathcal Z,\mathcal K)$ be the unique solution \cite[Theorem~5.2]{EKPPQ97} of the reflected BSDE
		\begin{equation}\label{eq:RBSDE}
			\begin{cases}
				\mathcal Y_t=X^\F_T+\displaystyle\int_t^T\lambda_s\big(h_s-\mathcal Y_s\big)\,ds+\mathcal K_T-\mathcal K_t-\int_t^T\mathcal Z_s\,dW_s,\qquad t\in[0,T],\\[2mm]
				\mathcal Y_t\ge X^\F_t,\qquad \displaystyle\int_0^T(\mathcal Y_t-X^\F_t)\,d\mathcal K_t=0 .
			\end{cases}
		\end{equation}
		Then $S^\G_t=\mathcal Y_t$ on $\{t<\tau\}$, and $S^\G_t=S^{(\tau)}_t$ on $\{\tau\le t\}$. If, moreover, for each $u$ the after-default reward $Y(u)$ is continuous with $\E[\sup_{t}|Y_t(u)|^2]<\infty$, then $S^{(u)}$ is the first component of the reflected BSDE on $[u,T]$ with zero driver, terminal value $Y_T(u)$ and obstacle $Y(u)$. (This identification requires the unweighted envelope; see Remark~\ref{rem:density-zero}.) The problem thus reduces to a family of reflected BSDEs after default, indexed by the default date, and a single reflected BSDE before default whose driver $\lambda_t(h_t-y)$ contains the value at default.
	\end{corollary}
	
	\begin{proof}
		The driver $f(s,y)=\lambda_s(h_s-y)$ is Lipschitz in $y$, and $f(\cdot,0)=\lambda h$ is square integrable, so \eqref{eq:RBSDE} has a unique solution. Set $B:=e^{-\Lambda}$ and $\bar{\mathcal Y}:=B\mathcal Y+\int_0^\cdot B_s\lambda_sh_s\,ds$. Itô's formula gives
		\[
		d\bar{\mathcal Y}_t=B_t\,d\mathcal Y_t-\lambda_tB_t\mathcal Y_t\,dt+B_t\lambda_th_t\,dt=-B_t\,d\mathcal K_t+B_t\mathcal Z_t\,dW_t .
		\]
		Hence $\bar{\mathcal Y}$ solves the reflected BSDE with zero driver, continuous obstacle $\widetilde X=BX^\F+\int_0^\cdot B\lambda h\,ds$ (see \eqref{eq:Atilde-J}, since $S^{(u)}_u\,d\Do_u=\lambda_uB_uh_u\,du$) and terminal value $\widetilde X_T$. Its increasing process is $\int B\,d\mathcal K$, and the Skorokhod condition holds because $\{\bar{\mathcal Y}=\widetilde X\}=\{\mathcal Y=X^\F\}$. By \cite[Proposition~2.3]{EKPPQ97}, $\bar{\mathcal Y}=U$, the $\F$-Snell envelope of $\widetilde X$. Since $\widetilde A=\int_0^\cdot B\lambda h\,ds$, Theorem~\ref{thm:main} gives $S^\G=(U-\widetilde A)/G=\mathcal Y$ on $\lb0,\tau\llbracket$. The after-default statements follow from Corollary~\ref{cor:immersion} and \cite[Proposition~2.3]{EKPPQ97}.
	\end{proof}
	
	\begin{remark}
		Corollary~\ref{cor:RBSDE} is the optimal stopping counterpart of the decomposition of BSDEs with jumps in \cite{KL14} and of the control decomposition in \cite{Pham10}. In the stopped case of \cite{CA24}, $h$ is the payoff at default, and \eqref{eq:RBSDE} is the classical reflected BSDE for vulnerable American claims with recovery. In the general case, $h$ is itself the value of an optimal stopping problem started at the default date.
	\end{remark}
	
	\section{An elementary example and concluding remarks}\label{sec:example}
	
	Let $\F$ be trivial, so that all $\F$-adapted processes are deterministic. Let $\tau$ have law $\eta$ with survival function $\bar G(t)=\eta((t,\infty])>0$, and let the reward be $X^\G_t=x(t)$ for $t<\tau$ and $X^\G_t=y(t,\tau)$ for $t\ge\tau$, where $x$ is a bounded continuous function and $y$ is a bounded Borel function of $(t,u)$, continuous in $t$. Since $\F$ is the completed trivial filtration, $\F$-stopping times are a.s.\ constant. Here $p\equiv1$, the product filtration is $\hcF_t=\{\emptyset,\Omega\}\otimes\cB$, and Theorem~\ref{thm:Jacod} gives
	\[
	S^a_t(u)=\sup_{t\le s\le T}y(s,u)\quad(t\ge u),\qquad h(u)=\sup_{u\le s\le T}y(s,u).
	\]
	On $\{t<\tau\}$,
	\[
	S^\G_t=\sup_{r\in[t,T]}\Big\{x(r)\,\PP(\tau>r\,|\,\tau>t)+\E\big[h(\tau)\1_{\{\tau\le r\}}\,\big|\,\tau>t\big]\Big\}.
	\]
	This is the intuitive answer. A $\G$-agent chooses a date $r$ at which to stop if no default has occurred by then. If default occurs first, at some date $u\le r$, the agent switches to the best post-default date, which yields $h(u)$. When $y$ increases in its first argument, $h(u)=y(T,u)$, and default can make waiting strictly more attractive than in the stopped case of \cite{CA24}, where the payoff at default would be $y(u,u)$.
	
	
	\subsection*{Concluding remarks}
	In this work, we solved the optimal stopping problem in the progressively enlarged filtration for rewards that are not stopped at the random time. The decomposition \eqref{eq:main} holds for every random time, and Jacod's hypothesis is only used to express the after-default value in $\F$-terms. Several directions remain open. 
	
	(i) For honest times, the conditional law of $\tau$ given $\cF_T$ is singular with respect to its law on $\{\tau<T\}$, so Section~\ref{sec:Jacod} does not apply. An explicit $\F$-description of $\hV$ in that case, using the decomposition of $\G$-optional processes in \cite[Corollary~5.12]{AJ17}, is an interesting problem. 
	
	(ii) The extension to rewards with irregular paths, in the spirit of \cite{KQ12} and of reflected BSDEs with irregular obstacles and default \cite{Elm25}, would require a version of the transfer Lemma~\ref{lem:product} for Mertens-type decompositions. 
	
	(iii) Several ordered random times can be treated recursively with Theorem~\ref{thm:DP}, as in the multi-default setting of \cite{Pham10}.

	\section*{Acknowledgements}
	The author is grateful to Professor \textbf{Mohamed El Otmani} for helpful discussions and valuable comments, and to Professor \textbf{Youssef Ouknine} for his insightful remarks, corrections and suggestions, which have significantly improved the final version of the manuscript.
	
	\section*{Statements and declarations}
	\noindent\textbf{Funding.} No funding was received for conducting this study.
	
	\noindent\textbf{Competing interests.} The author has no competing interests to declare that are relevant to the content of this article.
	
	\noindent\textbf{Data availability.} Data sharing is not applicable to this article, as no datasets were generated or analysed during the current study.
	
	\noindent\textbf{Use of AI tools.} AI-assisted tools were used only to improve the language of the manuscript. The author reviewed and edited the text and takes full responsibility for the content of the publication.

\end{document}